\documentclass{amsart}
\usepackage{amsmath}
\usepackage{amssymb}
\usepackage{amsthm}
\usepackage[msc-links,abbrev]{amsrefs}
\usepackage{hyperref}
\usepackage[noabbrev,capitalize]{cleveref}
\usepackage{mathrsfs}
\usepackage{mathtools}
\usepackage{slashed}
\usepackage{comment}

\DeclareMathOperator{\Tr}{Tr}
\DeclareMathOperator{\tr}{tr}
\DeclareMathOperator{\Vol}{Vol}
\DeclareMathOperator{\dvol}{dV}

\DeclareMathOperator{\supp}{supp}

\DeclareMathOperator{\Ric}{Ric}

\DeclareMathOperator{\Rm}{Rm}

\DeclareMathOperator{\End}{End}

\DeclareMathOperator{\Iso}{Iso}

\DeclareMathOperator{\lots}{l.o.t.}

\DeclareMathOperator{\Lip}{Lip}

\newcommand{\defn}[1]{{\boldmath\bfseries#1}}

\newcommand{\Qsec}{Q_{\mathrm{sec}}}
\newcommand{\Qein}{Q_{\mathrm{Ein}}}
\newcommand{\Qmin}{\mathcal{Q}_{\mathrm{curv}}}

\newcommand{\Gr}{\mathrm{Gr}}

\newcommand{\oJ}{\overline{J}}

\newcommand{\hg}{\widehat{g}}
\newcommand{\hh}{\widehat{h}}

\newcommand{\hJ}{\widehat{J}}

\newcommand{\hP}{\widehat{P}}

\newcommand{\hR}{\widehat{R}}

\newcommand{\hDelta}{\widehat{\Delta}}

\newcommand{\hnabla}{\widehat{\nabla}}

\newcommand{\lp}{\langle}
\newcommand{\rp}{\rangle}
\newcommand{\lv}{\lvert}
\newcommand{\rv}{\rvert}
\newcommand{\lV}{\lVert}
\newcommand{\rV}{\rVert}

\newcommand{\bCP}{\mathbb{C}P}

\newcommand{\mE}{\mathcal{E}}

\newcommand{\mY}{\mathcal{Y}}

\newcommand{\kc}{\mathfrak{c}}

\newcommand{\bN}{\mathbb{N}}

\newcommand{\bR}{\mathbb{R}}

\newcommand{\bZ}{\mathbb{Z}}

\newcommand{\sff}{{I \negthickspace I}}
\newcommand{\tfss}{\mathring{\sff}}
\newcommand{\hsff}{\widehat{\sff}}

\newcommand{\Yext}{Y^{\mathrm{ext}}}

\def\sideremark#1{\ifvmode\leavevmode\fi\vadjust{\vbox to0pt{\vss
 \hbox to 0pt{\hskip\hsize\hskip1em
 \vbox{\hsize3cm\tiny\raggedright\pretolerance10000
 \noindent #1\hfill}\hss}\vbox to8pt{\vfil}\vss}}}

\newcommand{\suchthat}{\mathrel{}:\mathrel{}}

\newtheorem{theorem}{Theorem}[section]
\newtheorem{proposition}[theorem]{Proposition}
\newtheorem{lemma}[theorem]{Lemma}
\newtheorem{corollary}[theorem]{Corollary}

\theoremstyle{definition}

\theoremstyle{remark}
\newtheorem{remark}[theorem]{Remark}

\numberwithin{equation}{section}

\begin{document}

\title[Nonexistence of compact minimal submanifolds]{Obstructions to the existence of compact minimal submanifolds in noncompact manifolds}
\author[J.\ S.\ Case]{Jeffrey S. Case}
\address{109 McAllister Building \\ Penn State University \\ University Park, PA 16802 \\ USA}
\email{jscase@psu.edu}
\author[D.\ Mengesha]{Dawit Mengesha}
\address{109 McAllister Building \\ Penn State University \\ University Park, PA 16802 \\ USA}
\email{dym5466@psu.edu}
\author[S.\ P\'erez-Ayala]{Samuel P\'erez-Ayala}
\address{Department of Mathematics \\ Princeton University \\ Princeton, NJ 08544 \\ USA}
\email{sperezayala@princeton.edu}
\author[A.\ J.\ Tyrrell]{Aaron J. Tyrrell}
\address{Department of Mathematics \\ University of Notre Dame \\ Notre Dame, IN 46556 \\ USA}
\email{atyrrell@nd.edu}
\begin{abstract}
    We prove two generalizations of the classical fact that hyperbolic space does not admit compact minimal submanifolds.
    Our first result, which is based on the extrinsic conformal Laplacian, implies that conformally compact Einstein manifolds that admit a compactification in the positive $\Gamma_{k+1}$-cone do not admit compact minimal submanifolds of codimension $k$ or less.
    This result also recovers a topological obstruction to the existence of a solution of the $\sigma_k$-Loewner--Nirenberg problem.
    Our second result, which is based on solutions of $\Delta u = -nu$, implies that conformally compact Einstein $n$-manifolds whose Weyl curvature has small $L^{n/2}$-norm and whose conformal infinity has nonnegative Yamabe constant do not admit compact minimal submanifolds of codimension strictly less than $n/2$.
    Both results imply homological vanishing results.
    Our results are sharp and generalize to a larger class of noncompact manifolds and their submanifolds.
\end{abstract}
\maketitle

\section{Introduction}
\label{sec:intro}

A classical problem of interest is to determine the moduli spaces of compact minimal and constant mean curvature submanifolds of a given Riemannian manifold.
In the case of a compact Riemannian manifold $(M^n,g)$, this moduli space is expected to be very large.
For example, Song~\cite{Song2023} showed that there are infinitely many geometrically distinct compact minimal hypersurfaces when $3 \leq n \leq 7$, and Mazurowski and Zhou~\cite{MazurowskiZhou2026} showed that there are infinitely many geometrically distinct compact hypersurfaces of constant nonzero mean curvature when $3 \leq n \leq 5$ and $g$ is generic.
By contrast, the moduli space of compact minimal submanifolds in a noncompact Riemannian manifold can be empty.
For example, Cartan--Hadamard manifolds, including hyperbolic space, do not admit compact minimal submanifolds.
Additional discussion can be found in the papers~\cites{Coskunuzer2021,HarveyLawson2012,HerreraRubioSalamanca2023,CoskunuzerHuangLoweVargasPallete2026} and references therein.

One proof that hyperbolic space $H^n$ does not admit a compact minimal surface is that any such surface would have negative Willmore energy, contradicting the fact that compact surfaces in $H^n$ have Willmore energy at least $4\pi$~\cites{LiYau1982,Willmore1965}.
More generally, one proof that Cartan--Hadamard manifolds do not admit compact minimal submanifolds uses strictly $k$-convex functions. Suppose that $u$ is a smooth $k$-convex function on a Riemannian manifold $(M^n,g)$;
i.e.\ $\tr \nabla^2u \vert_V \geq 0$ for every $k$-dimensional subspace $V \subset T_pM$.
It follows that if $\Sigma^k \subset M$ is a compact minimal submanifold, then $u \vert_\Sigma$ is subharmonic, and hence constant.
On Cartan--Hadamard manifolds, the square $\rho^2$ of the distance function is strictly convex;
indeed, if $\mathrm{sec}_g \leq -1$, then $u = \cosh \rho$ satisfies $\nabla^2u \geq ug$, and hence the mean curvature vector $H$---defined by $H := \frac{1}{k}\tr \sff$ on $k$-dimensional submanifolds---of any compact submanifold satisfies $\sup \left\vert H \right\vert > 1$.
See~\cite{HarveyLawson2012} for a more general perspective.

In this article we introduce two new obstructions to the existence of compact minimal submanifolds.
Both methods use ideas from conformal geometry, and their applications seem complementary.
The first obstruction, which is based on the extrinsic Yamabe constant~\cite{CaseMengesha2026}, generalizes the above obstruction via the Willmore energy.
The second obstruction, which is based on the properties of certain generalized eigenfunctions for the Laplacian on asymptotically hyperbolic manifolds~\cites{Lee1995,perezayala-tyrrell,PerezAyalaTyrrell2025}, is closer in spirit to the above obstruction via convex functions.

We begin by discussing applications of the obstruction via the extrinsic Yamabe constant. The \defn{$\sigma_k$-curvature}~\cite{Viaclovsky2000} of a Riemannian manifold $(M^n,g)$, $n \geq 3$, is the $k$-th elementary symmetric function
\begin{equation}
    \label{eqn:defn-sigmak}
    \sigma_k := \sum_{i_1 < \dotsm < i_k} \lambda_{i_1} \dotsm \lambda_{i_k}
\end{equation}
of the eigenvalues $\lambda_1 , \dotsc , \lambda_n$ of the \defn{Schouten tensor}
\begin{equation}
    \label{eqn:defn-schouten}
    P := \frac{1}{n-2} \left( \Ric - \frac{R}{2(n-1)}g \right) ,
\end{equation}
regarded as a section of $\End(TM)$ using $g^{-1}$.
The \defn{positive elliptic $k$-cone} of $(M^n,g)$ is the set
\begin{equation*}
    \Gamma_k^+ := \left\{ \hg = e^{2u}g \suchthat \sigma_1^{\hg}, \ldots, \sigma_k^{\hg}>0 \right\} .
\end{equation*}
Note that $\Gamma_{k+1}^+ \subset \Gamma_k^+$ and that $\Gamma_1^+ \not= \emptyset$ if and only if $g$ is conformal to a metric with positive scalar curvature.
Necessary and sufficient conditions for $\Gamma_2^+$ to be nonempty are known on compact manifolds~\cites{GeWang2013,GeLinWang2010,ChangGurskyYang2002}.
One application of our first obstruction is to the nonexistence of compact minimal submanifolds in certain conformally compact Einstein manifolds.

\begin{theorem}
    \label{thm:obstruction-sigma2}
    Let $(M^n,g)$ be a conformally compact Einstein manifold and suppose that $1 \leq k \leq n$ is such that $\Gamma_{k}^+ \not= \emptyset$.
    \begin{enumerate}
        \item \label{item:obstruction-sigma2-smooth} If $\Sigma^j \subset (M^n,g)$ is a compact minimal submanifold, then $j \leq n-k$.
        \item \label{item:obstruction-sigma2-topology} $H_j(M;\mathbb{Z}) = 0$ for all $j \geq n-k+1$.
    \end{enumerate}
\end{theorem}

Here a manifold $(M^n,g)$ is \defn{conformally compact} if $M$ is the interior of a compact manifold with boundary $\overline{M}$ and $r^2g$ extends to a sufficiently regular metric on $\overline{M}$ with $dr$ nowhere-vanishing along $\partial\overline{M}$ for some, and hence any, defining function $r$ for $\partial\overline{M}$.
The \defn{conformal infinity} $(\partial_\infty M,\kc_\infty)$ of $(M,g)$ is $(\partial\overline{M},[r^2g \vert_{T\partial\overline{M}}])$.
Hyperbolic $n$-space, which is a conformally compact Einstein manifold with conformal infinity the standard $(n-1)$-sphere, is conformal to an open domain in the round $n$-sphere, and hence Theorem~\ref{thm:obstruction-sigma2} generalizes the fact that hyperbolic space does not admit a compact minimal submanifold.
See Section~\ref{sec:background} for further discussion about conformal compactness and $\sigma_k$-curvatures, and see Corollary~\ref{cor:cce-obstruct-via-ellptic-k-positive} for a more general statement involving the smallness of the mean curvature.
Our proof of Theorem~\ref{thm:obstruction-sigma2}(\ref{item:obstruction-sigma2-topology}) uses an argument from geometric measure theory, given in Section~\ref{sec:gmt}, to construct a compact minimal submanifold with singularities corresponding to a nonzero integer homology class.

A sufficient condition for $\Gamma_1^+$ to be nonempty is that the conformal infinity of $(M^n,g)$ has nonnegative Yamabe constant~\cites{Lee1995,Qing2003}.
In light of Theorem~\ref{thm:obstruction-sigma2}, it is desirable to find a condition on the conformal infinity that implies that $\Gamma_k^+ \not= \emptyset$.

Theorem~\ref{thm:obstruction-sigma2} can be regarded as an analogue of the fact, due to Witten and Yau~\cite{WittenYau1999} (see also~\cites{CaiGalloway1999,HijaziMontielRaulot2020}), that if $(M^n,g)$ is a conformally compact Einstein manifold whose conformal infinity has nonnegative Yamabe constant, then $H_{n-1}(M,\mathbb{Z})=0$.
More generally, Munteanu and Wang~\cite{MunteanuWang2025} showed that, under an assumption on the bottom of the spectrum of $\Delta^{g}$, complete Riemannian manifolds $(M^n,g)$, $n \geq 4$, with $\Ric \geq -(n-1)g$ do not admit compact embedded minimal hypersurfaces;
when $n=4$, their assumption is that there are no $L^2$-eigenvalues, when $n=5$, it is equivalent to the nonemptiness of $\Gamma_1^\geq$---see Section~\ref{sec:background} for the definition of the cones $\Gamma_k^\geq$, $\Gamma_k^\leq$, and $\Gamma_k^-$---and when $n \geq 6$ it is weaker than either of these assumptions.
We emphasize that Theorem~\ref{thm:obstruction-sigma2} makes no assumptions on the stability, embeddedness, or (co)orientability of the minimal submanifold. 

The method used to prove Theorem~\ref{thm:obstruction-sigma2} also specializes to an obstruction to the smoothness of solutions to the \defn{$\sigma_k$-Loewner--Nirenberg problem}~\cites{MazzeoPacard2003,GonzalezLiNguyen2018,DuncanNguyen2025};
that is, the existence of a complete metric $g = u^{-2}\hg \in \Gamma_k^-$ in the complement of some closed subset $S$ of a compact Riemannian manifold $(M,\hg)$ such that $\sigma_k^{g} = (-1)^k$.
In this case we call $S$ the \defn{singular set} of $g$.

\begin{theorem}
    \label{thm:fang-gursky}
    Let $(M^n,\hg)$ be a compact Riemannian manifold for which $\hg \in \Gamma_k^{\geq}$.
    Suppose that $S \subset M$ is a compact subset and that $g = u^{-2}\hg$ is a solution of the $\sigma_k$-Loewner--Nirenberg problem with singular set $S$.
    \begin{enumerate}
        \item \label{item:fang-gursky-smooth} If $\Sigma^j \subset (M \setminus S,g)$ is a compact minimal submanifold, then $j \leq n-k$.
        \item \label{item:fang-gursky-topology} If $(M \setminus S , g)$ is conformally compact, then
        \begin{equation*}
            H_j( M \setminus S ; \bZ ) = 0 \quad \text{for all} \quad j \geq n - k + 1 .
        \end{equation*}
    \end{enumerate}
\end{theorem}

Statement~\ref{item:fang-gursky-topology} of Theorem~\ref{thm:fang-gursky} follows from Statement~\ref{item:fang-gursky-smooth} and the same geometric measure theoretic argument used to prove Theorem~\ref{thm:obstruction-sigma2}(\ref{item:obstruction-sigma2-topology}).
Our proof of Theorem~\ref{thm:fang-gursky}(\ref{item:fang-gursky-smooth}) readily generalizes to $C^2$-solutions $g$ of the $\sigma_k$-Loewner--Nirenberg problem, but we have not made an effort to find the optimal regularity statement.

Theorem~\ref{thm:fang-gursky}(\ref{item:fang-gursky-smooth}) was first proved by Li and Nguyen~\cite{LiNguyen2021} on domains in $\mathbb{R}^n$ under a weaker regularity assumption on $u$.
Li, Nguyen, and Xiong~\cite{LiNguyenXiong2023} proved that if $M$ is a bounded domain in $\mathbb{R}^n$ and if $S = \partial M$, then $u$ is polyhomogeneous, and hence the conformal compactness assumption is automatic in this setting.
By contrast, Theorem~\ref{thm:fang-gursky}(\ref{item:fang-gursky-topology}) was first proved by Fang and Gursky~\cite{FangGursky2026} under a weaker asymptotic assumption using a Morse theoretic argument.
While we weaken the assumptions of Theorem~\ref{thm:fang-gursky}(\ref{item:fang-gursky-topology}) in Section~\ref{sec:gmt}, our asymptotic assumption is still stronger than that used by Fang and Gursky.

Theorems~\ref{thm:obstruction-sigma2} and~\ref{thm:fang-gursky} follow from properties of the \defn{extrinsic Yamabe constant}
\begin{equation}
    \label{eqn:extrinsic-yamabe-constant}
    \begin{aligned}
        \Yext_{\Qein}(\Sigma^k;M^n,\kc) & := \sup \left\{ \int_\Sigma \Qein^h \dvol_h \suchthat h \in j^\ast\kc , \Vol_h(\Sigma) = 1 \right\} , && \text{if $k=1$} , \\
        \Yext_{\Qein}(\Sigma^k;M^n,\kc) & := \int_\Sigma \Qein^h \dvol_h , \qquad h \in j^\ast\kc, && \text{if $k=2$} , \\
        \Yext_{\Qein}(\Sigma^k;M^n,\kc) & := \inf \left\{ \int_\Sigma \Qein^h \dvol_h \suchthat h \in j^\ast\kc , \Vol_h(\Sigma) = 1 \right\} , && \text{if $k \geq 3$} ,
    \end{aligned}
\end{equation}
of a compact conformal submanifold $\Sigma^k \subset (M^n,\kc)$;
note the similarity to the definition of the Yamabe-type constant for the fourth-order $Q$-curvature~\cite{HangYang2016l}.
Here
\begin{equation}
    \label{eqn:defn-cgk-q}
    \Qein := \tr_{h} j^\ast P + \frac{k}{2}\lvert H \rvert^2
\end{equation}
is the extrinsic $Q$-curvature of Case, Graham, and Kuo~\cite{CaseGrahamKuo2023} and $j \colon \Sigma^k \to M^n$ is the immersion defining $\Sigma$ as a submanifold;
see Section~\ref{sec:yamabe} for a more general discussion.
The extrinsic Yamabe constant was introduced by Case and Mengesha~\cite{CaseMengesha2026} in the case $k \geq 3$ to study the sharp $L^2$-Michael--Simon inequality.
The basic idea underlying the proofs of Theorems~\ref{thm:obstruction-sigma2} and~\ref{thm:fang-gursky} is that if $(M,g)$ has suitably nonpositive Schouten tensor, then any $k$-dimensional compact minimal submanifold has nonpositive extrinsic $Q$-curvature, but the positivity assumptions in Theorems~\ref{thm:obstruction-sigma2} and~\ref{thm:fang-gursky} imply that the extrinsic Yamabe constant of \textit{any} submanifold is positive.

The above approach motivates the study of the \defn{extrinsic Yamabe $k$-content}
\begin{equation*}
    \mY_{\Qein,k}(M,\kc) := \inf \left\{ \Yext_{\Qein}(\Sigma^k;M,\kc) \suchthat \text{$\Sigma^k$ is a compact submanifold of $M$} \right\}
\end{equation*}
of a conformal manifold $(M^n,\kc)$.
For example, results of Willmore~\cite{Willmore1965}, Li and Yau~\cite{LiYau1982}, and Case and Mengesha~\cite{CaseMengesha2026} together imply that the extrinsic Yamabe $k$-content, $k \geq 2$, of the round $n$-sphere is
\begin{equation*}
    \mY_{\Qein,k}\bigl( S^n,[d\theta^2] \bigr) = \frac{k}{2}\Vol(S^k)^{2/k} .
\end{equation*}
In Section \ref{sec:obstruct-via-yamabe}, we use the extrinsic Yamabe $k$-content to obstruct the existence of $k$-dimensional compact minimal submanifolds, among other results. 

We conclude by discussing the main application of our obstruction via generalized eigenfunctions, namely a conformally invariant obstruction to the existence of a compact minimal submanifold of large dimension in a conformally compact Einstein manifold based on the $L^{n/2}$-norm of the Weyl tensor.

\begin{theorem}
    \label{thm:obstruction-via-l2-weyl}
    Let $n \geq 3$ be an integer.
    Given $\kappa \in (1/2,1)$, there is a constant $\varepsilon = \varepsilon(n,\kappa)>0$ such that if $(M^n,g)$ is a conformally compact Einstein manifold for which $Y(\partial_\infty M,\kc_\infty) \geq 0$ and
    \begin{equation}
        \label{eqn:l2-weyl-assumption}
        \int_M \lv W \rv^{n/2} \dvol \leq \varepsilon Y(\partial_\infty M,\kc_\infty)^{(n-1)/2} ,
    \end{equation}
    then any compact minimal submanifold of $(M^n,g)$ has dimension $k \leq n\kappa$.
\end{theorem}

When $n=3$, Theorem~\ref{thm:obstruction-via-l2-weyl} recovers the folkloric fact that a conformally compact Einstein manifold $(M^3,g)$ with conformal infinity of nonnegative total Gauss curvature cannot admit a compact minimal surface.
Theorem~\ref{thm:obstruction-via-l2-weyl} seems new even in the context of conformally compact hyperbolic manifolds of dimension $n \geq 4$.
In Corollary~\ref{cor:obstruction-via-l2-weyl-sharp}, we show that Theorem~\ref{thm:obstruction-via-l2-weyl} is asymptotically sharp in the sense that the lower bound on $\kappa$ cannot be relaxed in a dimension-independent way.
Theorem~\ref{thm:obstruction-via-l2-weyl} is a special case of Theorem~\ref{thm:cmc-obstruction-via-l2-weyl}, which gives an obstruction to the existence of compact minimal submanifolds of small mean curvature.

There are two key ingredients in the proof of Theorem~\ref{thm:obstruction-via-l2-weyl}.
First, a Bochner-type argument implies that if $\| W \|_{L^\infty}$ is sufficiently small, then one can suitably bound the trace-free part of the Hessian of any solution of
\begin{equation}
    \label{eqn:scattering}
    \begin{cases}
        \Delta u + nu = 0 , & \text{in $M$} , \\
        u = O(r^{-1}) , & \text{near $\partial_\infty M$} ,
    \end{cases}
\end{equation}
on $(M^n,g)$ for which $u^{-2}g \vert_{T\partial_\infty M}$ has nonnegative scalar curvature;
see Proposition~\ref{prop:weyl-estimate-to-beta-function}.
(We define $\Delta := -\nabla^a\nabla_a$, so that $\Delta \geq 0$.)
This estimate implies a lower bound on the \defn{Lee $k$-content}~\cites{perezayala-tyrrell,PerezAyalaTyrrell2025}
\begin{equation*}
    \beta_k(M) := \sup \left\{ \inf_M \Tr_{(k)} \bigl( u^{-1} (\nabla^2u - ug) \bigr) \suchthat \text{$u$ solves Equation~\eqref{eqn:scattering}} \right\} ,
\end{equation*}
where $\Tr_{(k)}$ denotes the sum of the lowest $k$-eigenvalues,
that rules out the existence of a $k$-dimensional compact minimal submanifold;
see Proposition~\ref{prop:obstruction-via-beta-invariant}.
The latter result generalizes the fact that hyperbolic space does not admit a compact minimal submanifold.
Second, Chang, Yang, and Zhang~\cite{ChangYangZhang2025} showed that for any $C>0$, one can choose $\varepsilon>0$ such that Inequality~\eqref{eqn:l2-weyl-assumption} implies that $\| W \|_{L^\infty} < C$.
Note in particular that
\begin{enumerate}
    \item Theorem~\ref{thm:obstruction-via-l2-weyl} does not assume anything about the topology of $M$, and
    \item our choice of $\varepsilon$ need not imply that $\sec^g \leq 0$.
\end{enumerate}
In particular, our setup does not force $(M^n,g)$ to be a Cartan--Hadamard manifold.

Theorem~\ref{thm:obstruction-via-l2-weyl} rules out the existence of compact minimal submanifolds of large dimension without assuming embeddability, stability, or (co)orientability.
Moreover, our method is strong enough to rule out the existence of compact minimal submanifolds in the viscosity sense of White~\cite{White2016}.
In particular, we also obtain a topological constraint on conformally compact Einstein $n$-manifolds with Weyl tensor of small $L^{n/2}$-norm.

\begin{corollary}
    \label{cor:topological-obstruction-via-l2-weyl}
    Let $n \geq 3$ be an integer.
    Given an integer $k > n/2$, there is a constant $\varepsilon = \varepsilon(n,k)>0$ such that if $(M^n,g)$ is a conformally compact Einstein manifold for which $Y(\partial_\infty M,\kc_\infty) \geq 0$ and
    \begin{equation*}
        \int_M \lv W \rv^{n/2} \dvol \leq \varepsilon Y(\partial_\infty M,\kc_\infty)^{(n-1)/2} ,
    \end{equation*}
    then $H_j(M;\mathbb{Z})=0$ for all $j \geq k$.
\end{corollary}

Corollary~\ref{cor:topological-obstruction-via-l2-weyl} seems new even on conformally compact hyperbolic manifolds.

The closest analogue of Corollary~\ref{cor:topological-obstruction-via-l2-weyl} in the literature, due to Chang, Yang, and Zhang~\cite{ChangYangZhang2025}, is the statement that there is an $\varepsilon>0$ such that if $(M^n,g)$ satisfies the hypotheses of Corollary~\ref{cor:topological-obstruction-via-l2-weyl} and has conformal infinity equal to the conformal class of a Riemannian product $S_\lambda^1 \times S^{n-2}$, then $(M^n,g)$ is hyperbolic.

Theorems~\ref{thm:obstruction-sigma2}, \ref{thm:fang-gursky}, and~\ref{thm:obstruction-via-l2-weyl} are all sharp, in the sense that the underlying technical results involving the extrinsic Yamabe constant and the Lee $k$-content are sharp;
see Section~\ref{sec:examples} for details.

\subsection{Organization of the paper}
This paper is organized as follows.

In Section~\ref{sec:background} we collect background and fix notation pertaining to Riemannian manifolds, $\sigma_k$-curvatures, elliptic $k$-cones, conformally compact manifolds, and sets with mean curvature bounds in the viscosity sense.

In Section~\ref{sec:yamabe} we give a general discussion of second-order extrinsic Yamabe constants and develop their properties in analogy with the Yamabe constant.

In Section~\ref{sec:obstruct-via-yamabe} we discuss the extrinsic Yamabe $k$-content and its role in obstructing the existence of compact minimal submanifolds with small mean curvature.
Many applications of this obstruction are given, including generalizations of Theorems~\ref{thm:obstruction-sigma2}(\ref{item:obstruction-sigma2-smooth}) and~\ref{thm:fang-gursky}(\ref{item:fang-gursky-smooth}).

In Section~\ref{sec:gmt} we give a sufficient condition, which is satisfied by conformally compact manifolds, for a noncompact Riemannian manifold $(M^n,g)$ with $H_j(M,\mathbb{Z}) \not= 0$ to admit a $j$-dimensional compact minimal submanifold with negligible singular set.
As an application, we prove Theorems~\ref{thm:obstruction-sigma2}(\ref{item:obstruction-sigma2-topology}) and~\ref{thm:fang-gursky}(\ref{item:fang-gursky-topology}).

In Section~\ref{sec:beta} we recall and develop essential properties of solutions of Equation~\eqref{eqn:scattering} on asymptotically hyperbolic manifolds.

In Section~\ref{sec:obstruct-via-beta} we prove a general obstruction to the existence of compact minimal submanifolds based on the Lee $k$-content.
Many applications of this obstruction are given, including Theorem~\ref{thm:obstruction-via-l2-weyl} and Corollary~\ref{cor:topological-obstruction-via-l2-weyl}.

In Section~\ref{sec:examples} we discuss the sharpness of our results through a careful study of certain conformally compact hyperbolic manifolds.

\section*{Declarations}

\subsection*{Acknowledgements}
We thank Baris Coskunuzer for a discussion about compact minimal submanifolds of hyperbolic $3$-manifolds, Matthew Gursky for discussions about the $\sigma_k$-Loewner--Nirenberg problem, and Ovidiu Munteanu for a discussion about nonexistence results for compact minimal submanifolds .

\subsection*{Funding}
JSC was partially supported by a Simons Foundation Collaboration Grant for
Mathematicians.
JSC and DM were partially supported by the National Science Foundation under Award No.\ DMS-2505606.

\subsection*{AI Statement}
ChatGPT was used to simplify Equation~\eqref{eqn:ai-first-round-computation}.
AI tools were not used in any other part of the research or writing of this paper.

\section{Background and conventions}
\label{sec:background}

In this section we collect necessary background and fix our conventions.

\subsection{Riemannian and conformal manifolds}

Let $(M^n,g)$ be a Riemannian manifold.
We denote by $\nabla$ its Levi-Civita connection on tensor products of $TM$ and $T^\ast M$.
The \defn{Laplacian} $\Delta \colon C^\infty(M) \to C^\infty(M)$ is
\begin{equation*}
    \Delta u := -\tr \nabla^2u .
\end{equation*}
Thus $\Delta \geq 0$ as a formally self-adjoint operator on $C_c^{\infty}(M)$. 

The \defn{Riemann curvature tensor} $\Rm$ of $(M^n,g)$ is defined by
\begin{equation*}
    R_{ab}{}^c{}_dX^d = \nabla_a\nabla_bX^c - \nabla_b\nabla_aX^c
\end{equation*}
for all vector fields $X$ on $M$.
Denote by $\Gr_k(TM)$ the Grassmann bundle of $k$-dimensional subspaces of $TM$.
The \defn{sectional curvature} $K \colon \Gr_2(TM) \to \bR$ is
\begin{equation*}
    K(X \wedge Y) := R_{abcd}X^aX^cY^bY^d ,
\end{equation*}
where $X,Y$ are orthonormal.
The round $n$-sphere $(S^n,d\theta^2)$ has $K=1$. Given an integer $2 \leq k \leq n$, we define $K_k \colon \Gr_k(TM) \to \bR$ by
\begin{equation*}
    K_k(V) := \sum_{i<j} K(X_i \wedge X_j),
\end{equation*}
where $X_1,\dotsc,X_k$ is an orthonormal basis for $V$ (cf.\ \cites{BurkemperSearleWalsh2022,Labbi1997}).
Thus $K_2 = K$.
We define functions $\Tr^{(k)}K,\Tr_{(k)}K \in C^\infty(M)$ by
\begin{align*}
    (\Tr^{(k)}K)(x) := \sup \left\{ K_k(V) \suchthat V \in \Gr_k(T_xM) \right\} , \\
    (\Tr_{(k)}K)(x) := \inf \left\{ K_k(V) \suchthat V \in \Gr_k(T_xM) \right\} .
\end{align*}
We say that the sectional curvature of $(M^n,g)$ is
\begin{itemize}
    \item \defn{$k$-positive} if $\Tr_{(k)}K > 0$,
    \item \defn{$k$-nonnegative} if $\Tr_{(k)}K \geq 0$,
    \item \defn{$k$-nonpositive} if $\Tr^{(k)}K \leq 0$, and
    \item \defn{$k$-negative} if $\Tr^{(k)}K < 0$.
\end{itemize}

The \defn{Ricci curvature} is $R_{ab} := R_{ca}{}^c{}_b$ and the \defn{scalar curvature} is $R := R_a{}^a$.
The \defn{Weyl decomposition} of the Riemann curvature tensor is
\begin{equation*}
    R_{abcd} := W_{abcd} + P_{ac}g_{bd} + P_{bd}g_{ac} - P_{ad}g_{bc} - P_{bc}g_{ad}
\end{equation*}
into the (totally trace-free) \defn{Weyl tensor} $W$ and the Schouten tensor~\eqref{eqn:defn-schouten}.
Note that $\tr P := P_a{}^a = \frac{R}{2(n-1)}$ and that the Weyl tensor is conformally invariant:
\begin{equation*}
    W^{e^{2\Upsilon}g} = e^{2\Upsilon}W^g .
\end{equation*}

Given an integer $0 \leq k \leq n$ and a section $T \in C^\infty(M;\End(TM))$, we define functions $\Tr^{(k)}T,\Tr_{(k)}T\in C^{\infty}(M)$ by
\begin{align*}
    (\Tr^{(k)}T)(x) & := \sup \left\{ \lp T, \Pi_V \rp \suchthat V \in \Gr_k(T_xM) \right\} , \\
    (\Tr_{(k)}T)(x) & := \inf \left\{ \lp T, \Pi_V \rp \suchthat V \in \Gr_k(T_xM) \right\} ,
\end{align*}
where $\Pi_V \in \End(T_xM)$ is orthogonal projection onto $V$ and $\lp T , \Pi_V \rp := \tr T\Pi_V$.

We say that the Schouten tensor of $(M^n,g)$ is
\begin{itemize}
    \item \defn{$k$-positive} if $\Tr_{(k)}P > 0$,
    \item \defn{$k$-nonnegative} if $\Tr_{(k)}P \geq 0$,
    \item \defn{$k$-nonpositive} if $\Tr^{(k)}P \leq 0$, and
    \item \defn{$k$-negative} if $\Tr^{(k)}P < 0$,
\end{itemize}
where $P$ is regarded as a section of $\End(TM)$ using the inverse metric $g^{-1}$.

Recall the definition~\eqref{eqn:defn-sigmak} of the $\sigma_k$-curvature.
The positive, nonnegative, nonpositive, and negative \defn{elliptic $k$-cones} on a conformal manifold $(M^n,\kc)$ are
\begin{align*}
    \Gamma_k^+ & := \left\{ g \in \kc \suchthat \text{$\sigma_j^g > 0$ for all $1 \leq j \leq k$} \right\} , \\
    \Gamma_k^\geq & := \left\{ g \in \kc \suchthat \text{$\sigma_j^g \geq 0$ for all $1 \leq j \leq k$} \right\} , \\
    \Gamma_k^\leq & := \left\{ g \in \kc \suchthat \text{$(-1)^j\sigma_j^g \geq 0$ for all $1 \leq j \leq k$} \right\} , \\
    \Gamma_k^- & := \left\{ g \in \kc \suchthat \text{$(-1)^j\sigma_j^g > 0$ for all $1 \leq j \leq k$} \right\} ,
\end{align*}
respectively.
These cones give sufficient conditions for the equation $\sigma_k(P^g) = f$ to be (degenerate) elliptic~\cite{Viaclovsky2000}. They also give sufficient conditions for the Schouten tensor to be $(n+1-k)$-signed.

\begin{lemma}
    \label{lem:cone-to-positivity}
    Let $(M^n,g)$ be a Riemannian manifold.
    \begin{enumerate}
        \item If $g \in \Gamma_k^{+}$, then $P^g$ is $(n+1-k)$-positive.
        \item If $g \in \Gamma_k^{\geq}$, then $P^g$ is $(n+1-k)$-nonnegative.
        \item If $g \in \Gamma_k^{\leq}$, then $P^g$ is $(n+1-k)$-nonpositive.
        \item If $g \in \Gamma_k^{-}$, then $P^g$ is $(n+1-k)$-negative.
    \end{enumerate}
\end{lemma}

\begin{proof}
    This follows from a general fact~\cite{LinTrudinger1994}*{Equation~(6)} about elementary symmetric functions.
\end{proof}

We sometimes need to estimate the magnitude of $\Tr^{(k)}T$ and $\Tr_{(k)}T$.
This can be done using the norm of $T$ (cf.\ \cite{WolkowiczStyan1980}*{Theorem~2.2}).

\begin{lemma}
    \label{lem:subtrace-to-norm}
    Let $(M^n,g)$ be a Riemannian manifold and let $T$ be a trace-free section of $\End(TM)$.
    If $V \in C^\infty(M;\Gr_k(TM))$, then
    \begin{equation*}
        \lp T, \Pi_V \rp^2 \leq \frac{k(n-k)}{n}\lvert T \rvert^2 ,
    \end{equation*}
    where $\lvert T \rvert^2 := \lp T , T \rp = \tr T^2$.
\end{lemma}

\begin{proof}
    Note that $\Pi_V - \frac{k}{n}I$ is trace-free, where $I$ is the identity section of $\End(TM)$.
    Since $T$ is trace-free, we conclude, using the Cauchy--Schwarz inequality, that
    \begin{equation*}
        \lp T, \Pi_V \rp^2 = \left\langle T , \Pi_V - \frac{k}{n}I \right\rangle^2 \leq \left| T \right|^2 \left| \Pi_V - \frac{k}{n}I \right|^2 = \frac{k(n-k)}{n}\lv T \rv^2 . \qedhere
    \end{equation*}
\end{proof}

\subsection{Riemannian and conformal submanifolds}

A \defn{$k$-dimensional submanifold} $\Sigma^k \subset M$ is a $k$-manifold $\Sigma$, $k < n$, together with an immersion $j \colon \Sigma \rightarrow M$.
We say that $\Sigma \subset M$ is \defn{compact} if $\Sigma$ is compact.
If $(M^n,g)$ is Riemannian, then there is a $g$-orthogonal splitting of the pullback bundle
\begin{equation}
    \label{eqn:submanifold-splitting}
    j^\ast TM = T\Sigma \oplus N\Sigma,
\end{equation}
where $T\Sigma$ denotes the image of the tangent bundle of $\Sigma$ under the isomorphism $j_\ast$.
The \defn{second fundamental form} is the section $\sff$ of $S^2T^\ast \Sigma \otimes N\Sigma$ defined by
\begin{equation*}
    \sff(X,Y) := (\nabla_XY)^\bot ,
\end{equation*}
where $\bot$ denotes the orthogonal projection onto $N\Sigma$.
One readily checks that
\begin{equation}
    \label{eqn:splitting}
    \nabla^g_XY = \nabla^{j^\ast g}_XY + \sff(X,Y) .
\end{equation}
The \defn{mean curvature vector} is $H := \frac{1}{k}\tr\sff$.
Equation~\eqref{eqn:splitting} implies that
\begin{equation}
    \label{eqn:laplacian-to-extrinsic-hessian}
    \tr_{j^\ast g} j^\ast (\nabla^g)^2 u = -\Delta^{j^\ast g} (j^\ast u) - k \, du(H^g) .
\end{equation}
for any $u \in C^\infty(M)$.

A \defn{conformal submanifold} $\Sigma^k \subset (M^n,\kc)$ is a submanifold $\Sigma^k \subset M$ together with a choice of conformal structure $\kc$ on $M$.
In this case the orthogonal splitting~\eqref{eqn:submanifold-splitting} still makes sense, and the immersion $j$ induces a conformal structure $j^\ast\kc$ on $\Sigma$;
it is the conformal class of $[j^\ast g]$ for some, and hence any, $g \in \kc$.
Given $h \in j^\ast \kc$, one can locally, but not necessarily globally, pick $g \in \kc$ such that $h = j^\ast g$.

A \defn{natural submanifold tensor}~\cite{GrahamKuo2024} is an assignment to each Riemannian submanifold $\Sigma^k \subset (M^n,g)$ of a tensor built from linear combinations of partial contractions of tensor products of covariant derivatives of the curvature $\Rm^g$ and the second fundamental form $\sff^g$.
An \defn{extrinsic invariant} of a conformal submanifold is a natural submanifold scalar that depends only on a choice of metric $h \in j^\ast\kc$, rather than a choice of local extension $g \in \kc$.
Examples include the pullback $j^\ast W$ of the Weyl tensor, which is a section of $S^2\Lambda^2T^\ast\Sigma$, the trace-free part
\begin{equation*}
    \tfss := \sff - Hg
\end{equation*}
of the second-fundamental form, which is a section of $S_0^2T^\ast\Sigma \otimes N\Sigma$, and the extrinsic $Q$-curvature $\Qein$~\cite{CaseGrahamKuo2023} which is a section of the trivial line bundle.
We denote
\begin{equation*}
    \tr^2 j^\ast W := W_{\alpha\beta}{}^{\alpha\beta} ;
\end{equation*}
i.e.\ $\tr^2 j^\ast W$ is the iterated trace of $j^\ast W$.
Note that
\begin{equation*}
    K_k(T\Sigma) = \frac{1}{2}\tr^2 j^\ast \Rm = \frac{1}{2}\tr^2 j^\ast W + (k-1)\tr j^\ast P .
\end{equation*}

\subsection{Conformally compact manifolds}

A Riemannian manifold $(M^n,g)$ is \defn{conformally compact} if $M$ is the interior of a compact manifold with boundary $\overline{M}$ and if $r^2g$ extends to a $C^{2,\alpha}$-metric on $\overline{M}$ such that $r^2g|_{T\partial \overline{M}}$ is smooth for some, and hence any, defining function $r$ for $\partial\overline{M} \subset \overline{M}$.
The \defn{conformal infinity}
\begin{equation*}
    (\partial_\infty M, \kc_\infty) := \bigl( \partial\overline{M} , [ r^2g \vert_{T\partial\overline{M}}] \bigr)
\end{equation*}
is independent of the choice of $r$.
For each $h \in \kc_\infty$ there is a defining function $r$ for $\partial\overline{M}$ such that $h = r^2g \vert_{T\partial\overline{M}}$;
in this case we say that $r$ is \defn{associated to $h$}.
We say that $(M^n,g)$ is \defn{asymptotically hyperbolic} if additionally $\lvert dr \rvert_{r^2g} = 1$ on $\partial\overline{M}$ for some, and hence any, defining function $r$ for $\partial\overline{M}$.

A \defn{conformally compact Einstein manifold} is a conformally compact manifold $(M^n,g)$ such that $\Ric + (n-1)g = 0$.
Direct computation implies that if $(M^n,g)$ is conformally compact and Einstein, then its scalar curvature is negative (cf.\ Equation~\eqref{eqn:schouten-conformal-compactify});
this terminology is thus justified by scaling.
Some of our results also apply to conformally compact manifolds that are Einstein to low order.
We record here the geometric implications for the conformal infinity of two such conditions;
see~\cite{PerezAyalaTyrrell2025}*{Theorem~2} for additional results.

\begin{lemma}
    \label{lem:very-weakly-cce}
    A conformally compact manifold $(M^n,g)$ is asymptotically hyperbolic if and only if $\Ric + (n-1)g = o(r^{-2})$ for some, and hence any, defining function $r$ for $\partial_\infty M$.
    If additionally $\Ric + (n-1)g = o(r^{-1})$, then $\partial_\infty M$ is umbilic.
\end{lemma}

\begin{proof}
    Let $r$ be a defining function for $\partial_\infty M$.
    Set $\hg := r^2g$.
    The conformal transformation law for the Schouten tensor~\cite{Besse}*{Theorem~1.159(d)} yields
    \begin{equation}
        \label{eqn:schouten-conformal-compactify}
        P + \frac{1}{2}g = \hP + r^{-1}\hnabla^2r + \frac{1}{2}r^{-2}\bigl( 1 - \lvert \hnabla r \rvert^2 \bigr) \hg .
    \end{equation}
    It readily follows that $\Ric + (n-1)g = o(r^{-2})$ if and only if $\lvert \hnabla r \rvert^2 = 1$ along $\partial_\infty M$.

    Suppose now that $\Ric + (n-1)g = o(r^{-1})$.
    Since $r=0$ on $\partial_\infty M$, we deduce from Equation~\eqref{eqn:splitting} that
    \begin{equation}
        \label{eqn:cc-second-fundamental-form}
        \hnabla^2r \vert_{T\partial_\infty M} = - \langle \hsff , \hnabla r \rangle .
    \end{equation}
    Multiplying Equation~\eqref{eqn:schouten-conformal-compactify} by $r$ and pulling back to $\partial_\infty M$ then yields
    \begin{equation*}
        \langle \hsff , \hnabla r \rangle = \frac{1 - \lvert \hnabla r \rvert^2}{2r}\hg \vert_{T\partial_\infty M} .
    \end{equation*}
    In particular, the trace-free part of $\hsff$ vanishes, and so $\partial_\infty M$ is umbilic.
\end{proof}

\subsection{Submanifolds with bounded mean curvature in the viscosity sense}
\label{subsec:background/white}

Let $(M^n,g)$ be a Riemannian manifold.
Fix a positive integer $k < n$ and a constant $\lambda \geq 0$.
Following White~\cite{White2016}, we say that a compact subset $\Sigma \subset M$ is a \defn{$(k,\lambda)$-subset} if
\begin{equation*}
    (\Tr_{(k)} \nabla^2f)(p) \leq k\lambda \lvert \nabla f \rvert(p)
\end{equation*}
whenever $f \in C^2(M)$ and $p$ is a local maximum of $f \vert_\Sigma$.
(Our definition differs from that of White due to our different conventions for defining the mean curvature.)
It follows immediately from Equation~\eqref{eqn:laplacian-to-extrinsic-hessian} that if $\Sigma^k \subset M$ is a compact submanifold with $\lvert H \rvert \leq \lambda$, then $\Sigma$ is a $(k,\lambda)$-subset.

For our purpose, the most important fact about $(k,\lambda)$-sets is that if $\Sigma^k$ is a $k$-dimensional stationary varifold in $M$ with no generalized boundary, then the support of $\Sigma$ is a $(k,0)$-subset~\cite{White1973}*{Corollary~2.8}.
\section{Extrinsic Yamabe constants}
\label{sec:yamabe}

In this section we give a systematic treatment of second-order extrinsic Yamabe constants.
This constant was first introduced by Case and Mengesha~\cite{CaseMengesha2026} in the context of the second-order extrinsic $Q$-curvature~\eqref{eqn:defn-cgk-q} of Case, Graham, and Kuo~\cite{CaseGrahamKuo2023} on submanifolds of dimension $k \geq 3$.
We generalize their definition to arbitrary second-order extrinsic $Q$-curvatures and all submanifold dimensions.

A (second-order) \defn{extrinsic $Q$-curvature} on $k$-dimensional submanifolds is an extrinsic scalar $Q$ such that
\begin{equation}
    \label{eqn:defn-extrinsic-q}
    \left. \frac{\partial}{\partial t} \right|_{t=0} e^{2t\Upsilon}Q^{e^{2t\Upsilon}h} = \Delta^{h}  \Upsilon
\end{equation}
for all conformal submanifolds $\Sigma^k \subset (M^n,\kc)$, all $h\in j^\ast\kc$, and all $\Upsilon\in C^{\infty}(\Sigma)$.
The space of extrinsic $Q$-curvatures is the affine subspace
\begin{equation*}
    \mathcal{Q} := \left\{ \Qein + a\lvert \tfss \rvert^2 + b\tr^2_{j^\ast g} j^\ast W \suchthat a,b \in \mathbb{R} \right\}
\end{equation*}
of the space of extrinsic scalars~\cite{CaseMengesha2026}*{Lemma~5.1};
note that $\lvert \tfss \rvert^2$ and $\tr^2_{j^\ast g} j^\ast W$ are conformally invariant.
For example, both the intrinsic scalar $\oJ{}^h:=\frac{R^h}{2(k-1)}$ and the extrinsic scalar
\begin{equation}
    \label{eqn:defn-qsec}
    \Qsec := \frac{1}{k-1} K_k(T\Sigma) + \frac{k}{2}\lvert H \rvert^2 
\end{equation}
are extrinsic $Q$-curvatures;
indeed, the Gauss equation~\cite{CaseGrahamKuoTyrrellWaldron2023a}*{Equation~(4.9)} yields
\begin{align*}
    \oJ & = \Qein - \frac{1}{2(k-1)}\left( \lvert \tfss \rvert^2 - \tr^2 j^\ast W \right) , \\
    \Qsec & = \Qein + \frac{1}{2(k-1)}\tr^2 j^\ast W .
\end{align*}
The invariant $\Qsec$ arises, for example, in the work of Weiner~\cite{Weiner1978} on conformal invariants of surfaces and of Ilias and El Soufi~\cite{ElSoufiIlias1992} on eigenvalue estimates for submanifolds;
see also the work of Montiel and Urbano~\cite{MontielUrbano2002} that studies both $\Qein$ and $\Qsec$ on surfaces in $\bCP^2$.
Another, distinct, example arises in the work of Gover and Waldron~\cite{GoverWaldron2015} on hypersurfaces.

Let $Q$ be an extrinsic $Q$-curvature on $k$-dimensional submanifolds.
The \defn{extrinsic conformal $Q$-Laplacian} is the operator $L_Q \colon C^\infty(\Sigma) \to C^\infty(\Sigma)$ defined by
\begin{equation*}
    L_Qu := \Delta u + \frac{k-2}{2}Qu
\end{equation*}
for all conformal submanifolds $\Sigma^k \subset (M^n,\kc)$ and all $h \in \kc$.
Equation~\eqref{eqn:defn-extrinsic-q} and the conformal transformation law of the Laplacian~\cite{Besse}*{Theorem~1.159(j)} readily imply (cf.\ \cite{Branson1985}*{Equation~(1.23)}) that $L$ is conformally invariant:
\begin{equation}
    \label{eqn:extrinsic-conformal-laplacian-transformation}
    L_Q^{e^{2\Upsilon}h}(u) = e^{-\frac{k+2}{2}\Upsilon} L_Q^h\bigl( e^{\frac{k-2}{2}\Upsilon}u \bigr)
\end{equation}
for all $u,\Upsilon \in C^\infty(\Sigma)$.
The same argument also shows that
\begin{equation}
    \label{eqn:extrinsic-q-transformation}
    e^{2\Upsilon}Q^{e^{2\Upsilon}h} = Q^h + L_Q^h(\Upsilon)
\end{equation}
for all conformal surfaces $\Sigma^2 \subset (M^n,\kc)$, all $h \in j^\ast\kc$, and all $\Upsilon \in C^\infty(\Sigma)$.

Let $Q$ be an extrinsic $Q$-curvature on $k$-dimensional submanifolds.
The \defn{extrinsic $Q$-Yamabe energy} of a conformal submanifold $\Sigma^k \subset (M^n,\kc)$ is the functional $\mE_Q \colon C_c^\infty(\Sigma) \to \mathbb{R}$ defined by
\begin{equation*}
    \mE_Q(u) := \int_\Sigma u L_Qu \dvol .
\end{equation*}
Equation~\eqref{eqn:extrinsic-conformal-laplacian-transformation} implies that $\mE_Q$ is conformally invariant:
\begin{equation*}
    \mE_Q^{e^{2\Upsilon}h}(u) = \mE_Q^h\bigl( e^{\frac{k-2}{2}\Upsilon}u \bigr)
\end{equation*}
for all $u \in C_c^\infty(\Sigma)$ and all $\Upsilon \in C^\infty(\Sigma)$.

Generalizing Equation~\eqref{eqn:extrinsic-yamabe-constant}, the \defn{extrinsic $Q$-Yamabe constant} of a compact conformal submanifold $\Sigma^k \subset (M^n,\kc)$ is
\begin{align*}
    Y_Q(\Sigma^k;M^n,\kc) & := \sup \left\{ \int_\Sigma Q^h \dvol_h \suchthat h \in j^\ast\kc , \Vol_h(\Sigma) = 1 \right\} , && \text{if $k=1$} , \\
    Y_Q(\Sigma^k;M^n,\kc) & := \int_\Sigma Q^h \dvol_h , \qquad h \in j^\ast\kc, && \text{if $k=2$} , \\
    Y_Q(\Sigma^k;M^n,\kc) & := \inf \left\{ \int_\Sigma Q^h \dvol_h \suchthat h \in j^\ast\kc , \Vol_h(\Sigma) = 1 \right\} , && \text{if $k \geq 3$} .
\end{align*}
Since $\mE_Q(\lvert u \rvert) \leq \mE_Q(u)$, we readily deduce that if $k \not= 2$, then
\begin{equation}
    \label{eqn:yamabe-via-energy}
    Y_Q(\Sigma;M,\kc) = \frac{2}{k-2} \inf \left\{ \mE_Q(u) \suchthat u \in C^\infty(\Sigma) , \int_\Sigma \lvert u \rvert^{\frac{2k}{k-2}} \dvol = 1 \right\}.
\end{equation}
Applying Equation~\eqref{eqn:extrinsic-conformal-laplacian-transformation} if $k\not=2$ and Equation~\eqref{eqn:extrinsic-q-transformation} if $k=2$ yields the conformal invariance of the extrinsic $Q$-Yamabe constant.

\begin{remark}
    \label{rk:1d}
    The extrinsic $Q$-Yamabe constant on closed curves is generally nontrivial.
    For example, a result of Ai, Jun, and Wei~\cite{AiChouWei2001}*{Proposition~1.3} implies that if $S^1 \subset S^n$ is a geodesic in the round $n$-sphere, then $Y_{\Qein}(S^1;S^n,[d\theta^2]) = \pi$.
\end{remark}

The main result of this section is that the sign of the extrinsic $Q$-Yamabe constant is determined by the sign of $Q$ (cf.\ \cites{KazdanWarner1974,KazdanWarner1975}).
To that end, we write $f \gneqq 0$ (resp.\ $f \lneqq 0$) if $f$ is a nonnegative (resp.\ nonpositive) function that is not identically zero.

\begin{proposition}
    \label{prop:sign-of-extrinsic-yamabe-constant}
    Let $Q$ be an extrinsic $Q$-curvature and let $\Sigma^k \subset (M^n,\kc)$ be a compact conformal submanifold.
    \begin{enumerate}
        \item $Y_Q(\Sigma;M,\kc)>0$ if and only if there is an $h \in j^\ast\kc$ such that $Q^{h} \gneqq 0$.
        \item $Y_Q(\Sigma;M,\kc)=0$ if and only if there is an $h \in j^\ast\kc$ such that $Q^{h}=0$.
        \item $Y_Q(\Sigma;M,\kc)<0$ if and only if there is an $h \in j^\ast\kc$ such that $Q^{h} \lneqq 0$.
    \end{enumerate}
\end{proposition}

The cases $k=2$ and $k\not=2$ require separate proofs.
We start with the former.

\begin{proof}[Proof of Proposition~\ref{prop:sign-of-extrinsic-yamabe-constant} when $k=2$]
    Clearly $Y_Q(\Sigma;M,\kc)$ is positive (resp.\ zero, negative) if there is an $h \in j^\ast\kc$ such that $Q^{h} \gneqq0$ (resp.\ $Q^h = 0$, $Q^h \lneqq0$).
    
    Let $h \in j^\ast\kc$ be such that $\Vol_h(\Sigma)=1$.
    Then
    \begin{equation*}
        \int_\Sigma \left(Q^h - Y_Q(\Sigma;M,\kc)\right) \dvol_h = 0 .
    \end{equation*}
    Hence there is an $\Upsilon \in C^\infty(\Sigma)$ such that
    \begin{equation*}
        L_Q^h\Upsilon = Y_Q(\Sigma;M,\kc) - Q^h .
    \end{equation*}
    The conclusion follows by computing $Q^{e^{2\Upsilon}h}$ using Equation~\eqref{eqn:extrinsic-q-transformation}.
\end{proof}

The case $k \not= 2$ can be handled using the first eigenvalue
\begin{equation*}
    \lambda_1(L_Q,h) := \inf \left\{ \mE_Q(u) \suchthat u \in C^\infty(\Sigma) , \int_\Sigma u^2 \dvol = 1 \right\}
\end{equation*}
of the extrinsic conformal $Q$-Laplacian of a conformal submanifold $\Sigma^k \subset (M^n,\kc)$ and a choice of metric $h \in j^\ast \kc$.
While $\lambda_1(L_Q,h)$ is not conformally invariant, its sign correlates with that of the extrinsic $Q$-Yamabe constant.

\begin{lemma}
    \label{lem:sign-via-eigenvalue}
    Let $Q$ be an extrinsic $Q$-curvature, let $\Sigma^k \subset (M^n,\kc)$, $k \not= 2$, be a compact conformal submanifold, and let $h \in j^\ast \kc$.
    \begin{enumerate}
        \item $(k-2)Y_Q(\Sigma;M,\kc) < 0$ if and only if $\lambda_1(L_Q,h) < 0$. \item $(k-2)Y_Q(\Sigma;M,\kc) = 0$ if and only if $\lambda_1(L_Q,h) = 0$.
        \item $(k-2)Y_Q(\Sigma;M,\kc) > 0$ if and only if $\lambda_1(L_Q,h) > 0$.
    \end{enumerate}
\end{lemma}

\begin{proof}
    Equation~\eqref{eqn:yamabe-via-energy} immediately implies that $(k-2)Y_Q(\Sigma;M,\kc) < 0$ if and only if $\lambda_1(L_Q,h) < 0$.
    It thus suffices to show that
    \begin{enumerate}
        \item if $\lambda_1(L_Q,h)=0$, then $(k-2)Y_Q(\Sigma;M,\kc)=0$, and
        \item if $\lambda_1(L_Q,h)>0$, then $(k-2)Y_Q(\Sigma;M,\kc)>0$.
    \end{enumerate}

    Suppose that $\lambda_1(L_Q,h)=0$.
    Then $\mE_Q(u) \geq 0$ for all nonzero $u \in C^\infty(\Sigma)$.
    Since $L_Q = \Delta + \lots$, a standard minimization argument (e.g.\ \cite{LeeParker1987}*{Proposition~4.2}) yields a positive $u \in C^\infty(\Sigma)$ such that $\mE_Q(u) = 0$.
    Therefore $Y_Q(\Sigma;M,\kc)=0$.

    Suppose now that $\lambda_1(L_Q,h)>0$.
    If $k=1$, then H\"older's inequality yields
    \begin{equation*}
        \mE_Q(u) \geq \lambda_1(L_Q,h) \int_\Sigma u^2 \dvol \geq \lambda_1(L_Q,h)\Vol(\Sigma)^2
    \end{equation*}
    for all $u\in C^{\infty}(\Sigma)$ such that $\int \lvert u \rvert^{-2} \dvol=1$.
    If instead $k \geq 3$, then the Sobolev embedding $W^{1,2}(\Sigma) \subset L^{\frac{2k}{k-2}}(\Sigma)$ yields constants $A,B > 0$ such that
    \begin{equation*}
        A \leq \mE_Q(u) + B \int_\Sigma u^2 \dvol \leq \left( 1 + \frac{B}{\lambda_1(L_Q,h)} \right) \mathcal{E}_Q(u)
    \end{equation*}
    for all $u\in C^{\infty}(\Sigma)$ such that $\int_\Sigma \lvert u \rvert^{\frac{2k}{k-2}} \dvol=1$.
    Therefore $(k-2)Y_Q(\Sigma;M,\kc)>0$.
\end{proof}

We conclude this section by handling the remaining cases of Proposition~\ref{prop:sign-of-extrinsic-yamabe-constant}.

\begin{proof}[Proof of Proposition~\ref{prop:sign-of-extrinsic-yamabe-constant} when $k \not= 2$]
    Clearly $\lambda_1(L_Q,h)$ is positive (resp.\ zero, negative) if $h \in j^\ast\kc$ is such that $(k-2)Q^h \gneqq 0$ (resp.\ $Q^h = 0$, $(k-2)Q^h \lneqq 0$).
    The reverse implication now follows from Lemma~\ref{lem:sign-via-eigenvalue}.

    Let $h \in \kc$.
    By a standard minimization argument (e.g.\ \cite{LeeParker1987}*{Proposition~4.2}), there is a positive $u \in C^\infty(\Sigma)$ such that $L_Qu = \lambda_1(L_Q,h)u$.
    By rescaling $u$ if necessary, we may also assume that $\int u^{\frac{2k}{k-2}} \dvol = 1$.
    Equation~\eqref{eqn:extrinsic-conformal-laplacian-transformation} implies that $\hh := u^{\frac{4}{k-2}}h$ satisfies $\Vol_{\hh}(\Sigma) = 1$ and
    \begin{equation*}
        \frac{k-2}{2}Q^{\hh} = \lambda_1(L_Q,h)u^{-\frac{4}{k-2}} .
    \end{equation*}
    The forward implication now follows from Lemma~\ref{lem:sign-via-eigenvalue}.
\end{proof}

\section{Obstructions via the extrinsic Q-Yamabe constant}
\label{sec:obstruct-via-yamabe}

In this section we generalize the extrinsic Yamabe $k$-content and use it to deduce various obstruction and rigidity results involving compact submanifolds with small mean curvature.
Due to their potential applications, we primarily restrict our attention to extrinsic $Q$-curvatures in the set
\begin{equation*}
    \Qmin := \left\{ \Qein, \Qsec \right\} .
\end{equation*}
The key point is that if $Q \in \Qmin$, then $Q^{j^\ast g}$ is stated purely in terms of the mean curvature and either the Schouten tensor or the sectional curvature of $g$.

Let $Q$ be an extrinsic $Q$-curvature on $k$-dimensional submanifolds.
The \defn{extrinsic $Q$-Yamabe $k$-content} of a conformal manifold $(M^n,\kc)$ is
\begin{equation*}
    \mathcal{Y}_{Q,k}(M,\kc) := \inf \left\{  Y_Q(\Sigma^k;M,\kc) \suchthat \text{$\Sigma^k \subset (M,\kc)$ is compact} \right\} .
\end{equation*}
We emphasize that $M$ need not be compact.
There are some cases when the extrinsic $Q$-Yamabe $k$-content is known.
First, if $(M^n,\kc)$ can be conformally immersed into the round $n$-sphere and if $Q \in \Qmin$, then
\begin{equation*}
    \mathcal{Y}_{Q,k}(M,\kc) = \frac{k}{2}\Vol(S^k)^{\frac{2}{k}}
\end{equation*}
for all $k \geq 2$;
this follows from work of Willmore~\cite{Willmore1965}, Li and Yau~\cite{LiYau1982}, and Case and Mengesha~\cite{CaseMengesha2026}.
(Case and Mengesha~\cite{CaseMengesha2026}*{Theorem~1.9} also implicitly discuss the extrinsic $Q$-Yamabe $k$-content for general extrinsic $Q$-curvatures.)
Second, if $(M^n,g)$ is a Ricci-flat manifold that admits a $k$-dimensional compact minimal submanifold and $Q = \Qein$, then
\begin{equation*}
    \mathcal{Y}_{Q,k}(M,[g]) = 0 .
\end{equation*}
This follows readily from Equation~\eqref{eqn:defn-cgk-q} and Proposition~\ref{prop:sign-of-extrinsic-yamabe-constant}.

We begin by establishing two sufficient conditions for a conformal manifold to have nonnegative extrinsic $Q$-Yamabe $k$-content.
Our first condition involves $k$-positivity.

\begin{proposition}
    \label{prop:k-positive-to-yamabe-content}
    Let $Q \in \Qmin$, let $1 \leq k \leq n$ be an integer, and let $(M^n,\kc)$ be a conformal manifold.
    Suppose that either
    \begin{enumerate}
        \item $Q = \Qein$ and there is a $g \in \kc$ with $k$-nonnegative Schouten tensor, or
        \item $Q = \Qsec$ and there is a $g \in \kc$ with $k$-nonnegative sectional curvature.
    \end{enumerate}
    Then $\mY_{Q,k}(M^n,\kc) \geq 0$.
    Moreover, if there is a compact submanifold $\Sigma^k \subset (M^n, \kc)$ such that $Y_Q(\Sigma;M,\kc)=0$, then $\Sigma$ is minimal with respect to $g$ and
    \begin{enumerate}
        \item $P^g \vert_{T\Sigma} = 0$ if $Q = \Qein$, and
        \item $K^g \vert_{T\Sigma} = 0$ if $Q = \Qsec$.
    \end{enumerate}
\end{proposition}

\begin{proof}
    Let $g \in \kc$ have $k$-nonnegative Schouten tensor or $k$-nonnegative sectional curvature.
    Given a submanifold $\Sigma^k \subset (M,g)$, we deduce from Equations~\eqref{eqn:defn-cgk-q} or~\eqref{eqn:defn-qsec}, respectively, that
    \begin{equation*}
        Q^{j^\ast g} \geq 0
    \end{equation*}
    with equality if and only if $\Sigma$ is minimal and $P^g \vert_{T\Sigma}=0$ or $K^g \vert_{T\Sigma}=0$, respectively.
    The conclusion readily follows from Proposition~\ref{prop:sign-of-extrinsic-yamabe-constant}.
\end{proof}

Our second condition involves the nonnegative elliptic $k$-cones.

\begin{corollary}
    \label{cor:k-cone-positive-to-yamabe-content}
    Let $k$ be a positive integer and let $(M^n,\kc)$ be a conformal manifold such that $\Gamma_{n+1-k}^{\geq} \not= \emptyset$.
    Then
    \begin{equation*}
        \mY_{\Qein,k}(M^n,\kc) \geq 0 .
    \end{equation*}
    Moreover, if $\Sigma^k \subset (M^n,\kc)$ is a compact submanifold such that $Y_{\Qein}(\Sigma;M,\kc)=0$, then for each $g \in \Gamma_{n+1-k}^{\geq}$ it holds that $P^g \vert_{T\Sigma}=0$ and $\Sigma \subset (M,g)$ is minimal.
\end{corollary}

\begin{proof}
    This follows immediately from Lemma~\ref{lem:cone-to-positivity} and Proposition~\ref{prop:k-positive-to-yamabe-content}.
\end{proof}

We now present a general result that uses the extrinsic $Q$-Yamabe $k$-content to obstruct the existence of $k$-dimensional submanifolds with small mean curvature.

\begin{theorem}
    \label{thm:nonpositive-curvature-obstruct}
    Let $Q \in \Qmin$ and let $(M^n,\kc)$ be such that $\mY_{Q,k}(M^n,\kc) \geq 0$.
    Suppose that $g\in \kc$ is such that
    \begin{equation}
        \label{eqn:nonpositive-curvature-assumption}
        \begin{aligned}
            \sup_M \Tr^{(k)}P & \leq \frac{k\lambda}{2} , && \text{if $Q = \Qein$} , \\
            \sup_M \Tr^{(k)}K & \leq \frac{k(k-1)\lambda}{2} , && \text{if $Q = \Qsec$} ,
        \end{aligned}
    \end{equation}
    for some constant $\lambda \leq 0$.
    If $\Sigma^k \subset (M^n,g)$ is a compact submanifold, then
    \begin{equation*}
        \sup \left\vert H \right\vert \geq \sqrt{-\lambda}
    \end{equation*}
    with equality if and only if $\lvert H \rvert = \sqrt{-\lambda}$ and $\Sigma$ realizes $\mY_{Q,k}(M,\kc)=0$.
\end{theorem}

\begin{remark}
    In Corollary~\ref{cor:einstein-cmc-obstruct-sharp}, we show that this result is asymptotically sharp in the sense that there is a manifold $(M^n,g)$ satisfying $P^g = -\frac{1}{2}g$ and a sequence $(\Sigma_s)$ of compact constant mean curvature submanifolds in $(M,g)$ such that $\lvert H_s \rvert \to \sqrt{-\lambda}$ as $s \to \infty$.
\end{remark}

\begin{proof}
    Equation~\eqref{eqn:nonpositive-curvature-assumption} implies that
    \begin{equation*}
        Q \leq \frac{k}{2}\bigl( \lambda + \lvert H \rvert^2 \bigr)
    \end{equation*}
    with equality if and only if $P \vert_{T\Sigma} = \frac{\lambda}{2}$ and $Q = \Qein$, or $K \vert_{T\Sigma} = \lambda$ and $Q = \Qsec$.
    Since $\mathcal{Y}_{Q,k}(M,[g]) \geq 0$, we deduce from Proposition~\ref{prop:sign-of-extrinsic-yamabe-constant} that if $\lvert H \rvert\le \sqrt{-\lambda}$, then $\lvert H \rvert = \sqrt{-\lambda}$ and $Y_Q(\Sigma;M,\kc)=0$.
\end{proof}

The above results combine to give many obstructions to the existence of a compact minimal submanifold, all of which we formulate as rigidity results.

We begin with a generalization of the nonexistence of compact minimal submanifolds in hyperbolic space.
This result is sharp;
see Corollary~\ref{cor:obstruct-via-schouten-k-positive-sharp}.

\begin{corollary}
    \label{cor:obstruct-via-schouten-k-positive}
    Let $\Sigma^k \subset (M^n,g)$ be a compact minimal submanifold.
    Suppose that $P^g$ (resp.\ $K^g$) is $k$-nonpositive and that there is a metric $\hg \in [g]$ such that $P^{\hg}$ (resp.\ $K^{\hg}$) is $k$-nonnegative.
    Then $\Sigma^k \subset (M^n,\hg)$ is minimal and both $P^g$ and $P^{\hg}$ (resp.\ $K^g$ and $K^{\hg}$) restrict to zero on $T\Sigma$.
\end{corollary}

\begin{proof}
    Apply Proposition~\ref{prop:k-positive-to-yamabe-content} and Theorem~\ref{thm:nonpositive-curvature-obstruct}.
\end{proof}

\begin{remark}
    Corollary~\ref{cor:obstruct-via-schouten-k-positive} can also be proved using $k$-convex functions.
    For example, the formula~\cite{Besse}*{Theorem~1.159(d)}
    \begin{equation*}
        P^{u^{-2}g} = P^g + u^{-1}\nabla^2u - \frac{1}{2}u^{-2}\lv\nabla u\rv^2g 
    \end{equation*}
    implies that if $P^g$ is $k$-nonpositive and $P^{u^{-2}g}$ is $k$-nonnegative, then $u$ is $k$-convex;
    moreover, it is strictly $k$-convex in the open submanifold where $P^g$ is $k$-negative or $P^{\hg}$ is $k$-positive or $u$ is nonconstant.
\end{remark}

Corollary~\ref{cor:obstruct-via-schouten-k-positive} yields a generalization of Theorems~\ref{thm:obstruction-sigma2}(\ref{item:obstruction-sigma2-smooth}) and~\ref{thm:fang-gursky}(\ref{item:fang-gursky-smooth}).

\begin{corollary}
    \label{cor:obstruct-via-elliptic-k-positive}
    Let $(M^n,\kc)$ be such that $\Gamma_{n+1-k}^{\geq} \not= \emptyset$.
    Suppose there is minimal submanifold $\Sigma^k \subset (M^n,g)$ for some $g \in \Gamma_{n+1-k}^\leq$.
    Then $P^g \vert_{T\Sigma}=0$ and for each $\hg \in \Gamma_{n+1-k}^{\geq}$, it holds that $P^{\hg} \vert_{T\Sigma}=0$ and $\Sigma \subset (M,\hg)$ is minimal.
    In particular, $g \not\in \Gamma_{n+1-k}^-$ and $\hg \not\in \Gamma_{n+1-k}^+$.
\end{corollary}

\begin{remark}
    If $(M,\kc)$ is compact and $\Gamma_k^\geq$ and $\Gamma_k^\leq$ are both nonempty, then the sets $\Gamma_k^\geq$ and $\Gamma_k^{\le}$ are equal and consist of the scalar-flat metrics in $\kc$, if $k=1$, and of the Ricci-flat metrics, if $k \geq 2$.
    Thus Corollary~\ref{cor:obstruct-via-elliptic-k-positive} is most interesting when $M$ is noncompact.
\end{remark}

\begin{proof}
    Combine Lemma~\ref{lem:cone-to-positivity} and Corollary~\ref{cor:obstruct-via-schouten-k-positive}.
\end{proof}

\begin{proof}[Proof of Theorem~\ref{thm:obstruction-sigma2}(\ref{item:obstruction-sigma2-smooth})]
    Since $(M^n,g)$ is conformally compact Einstein, $g \in \Gamma_n^-$.
    The conclusion follows immediately from Corollary~\ref{cor:obstruct-via-elliptic-k-positive}.
\end{proof}

\begin{proof}[Proof of Theorem~\ref{thm:fang-gursky}(\ref{item:fang-gursky-smooth})]
    This follows immediately from Corollary~\ref{cor:obstruct-via-elliptic-k-positive}.
\end{proof}

The conclusion of Corollary~\ref{cor:obstruct-via-elliptic-k-positive} can be strengthened on conformally compact Einstein manifolds for which a nonnegative elliptic cone is nonempty. 

\begin{corollary}
    \label{cor:cce-obstruct-via-ellptic-k-positive}
    Let $(M^n,g)$ be a conformally compact Einstein manifold such that $\Gamma_{n+1-k}^{\geq} \not= \emptyset$.
    If $\Sigma^k \subset (M^n,g)$ is a compact submanifold, then $\sup \left\vert H \right\vert \geq 1$ with equality if and only if for each $\hg \in \Gamma_{n+1-k}^{\geq}$ it holds that $\Sigma \subset (M,\hg)$ is minimal and $P^{\hg} \vert_{T\Sigma} = 0$.
    In particular, if $(M^n,g)$ admits a $k$-dimensional compact minimal submanifold with $\sup \left| H \right| \leq 1$, then $\Gamma_{n+1-k}^+ = \emptyset$.
\end{corollary}

\begin{proof}
    Apply Corollary~\ref{cor:k-cone-positive-to-yamabe-content} and Theorem~\ref{thm:nonpositive-curvature-obstruct}.
\end{proof}

We conclude with a generalization of Corollary~\ref{cor:obstruct-via-elliptic-k-positive} for singular minimal submanifolds of the type that arise from minimizing the area of representatives of integral homology classes.

\begin{proposition}
    \label{prop:obstruct-via-elliptic-k-positive-singular}
    Let $(M^n,\kc)$ be such that $\Gamma_{n+1-k}^\geq \not= \emptyset$.
    Let $g \in \kc$ and suppose that $\Sigma^k \subset (M,g)$ is a compact minimal submanifold with singular set of codimension at least two.
    Then $g \not\in \Gamma_{n+1-k}^-$.
\end{proposition}

\begin{proof}
    If $k=1$, then $\Sigma^k$ is smooth and the conclusion follows from Corollary~\ref{cor:obstruct-via-elliptic-k-positive}.
    We may thus suppose that $k \geq 2$.

    Pick $\hg \in \Gamma_{n+1-k}^\geq$.
    Suppose to the contrary that $g \in \Gamma_{n+1-k}^-$.
    Let $\mathring{\Sigma} \subset \Sigma$ denote the regular part of $\Sigma$.
    Then $\mathring{\Sigma} \subset (M,g)$ is minimal.
    Lemma~\ref{lem:cone-to-positivity} implies that
    \begin{align*}
        \Qein^{j^\ast\hg} & \geq 0 , \\
        \Qein^{j^\ast g} & < 0 ,
    \end{align*}
    on $\mathring{\Sigma}$.
    Since $\Sigma \setminus \mathring{\Sigma}$ has codimension at least two, it has capacity zero~\cite{Wickramasekera2008}*{p.~89} (see also~\cite{Bellettini2025}*{Footnote~5}), and hence there is a sequence $(\eta_i)$ in $C_c^\infty(\mathring{\Sigma})$ such that $\eta_i \to 1$ in $W^{1,2}(\mathring{\Sigma})$.
    Write $\hg = e^{2\Upsilon}g$ and set $h := j^\ast g$ and $\upsilon := j^\ast\Upsilon$ on $\mathring{\Sigma}$.

    Suppose first that $k=2$.
    Equation~\eqref{eqn:extrinsic-q-transformation} implies that
    \begin{equation}
        \label{eqn:capacity-critical}
        0 \leq \int_{\mathring{\Sigma}} \Qein^{j^\ast \hg} \dvol_{j^\ast \hg} = \int_{\mathring{\Sigma}} \bigl( \Qein^{h} + \Delta^{h} \upsilon \bigr) \dvol_{h} < \int_{\mathring{\Sigma}} \Delta^{h}\upsilon \dvol_{h} .
    \end{equation}
    The minimality of $\mathring{\Sigma}$ implies that $\Delta^{h}\upsilon = -j^\ast\bigl((\nabla^g)^2\Upsilon\bigr)$.
    We then deduce that
    \begin{equation*}
        \int_{\mathring{\Sigma}} \Delta^{h}\upsilon \dvol_{h} = \lim_{i \to \infty} \int_{\mathring{\Sigma}} \eta_i \Delta^{h}\upsilon \dvol_{h} = \lim_{i \to \infty} \int_{\mathring{\Sigma}} \lp \nabla^{h}\eta_i , \nabla^{h}\upsilon \rp_{h} \dvol_{h} = 0 ,
    \end{equation*}
    contradicting Inequality~\eqref{eqn:capacity-critical}.

    Suppose now that $k \geq 3$.
    On the one hand, Equation~\eqref{eqn:extrinsic-conformal-laplacian-transformation} implies that
    \begin{equation}
        \label{eqn:capacity-subcritical}
        \int_{\mathring{\Sigma}} \eta_i L_{\Qein}^h \eta_i \dvol_h = \int_{\mathring{\Sigma}} \eta_i e^{-\frac{k-2}{2}\upsilon} L_{\Qein}^{j^\ast \hg} \bigl( \eta_i e^{-\frac{k-2}{2}\upsilon} \bigr) \dvol_{j^\ast \hg} \geq 0 .
    \end{equation}
    On the other hand, the fact $\eta_i \to 1$ in $W^{1,2}(\mathring{\Sigma})$ implies that
    \begin{equation*}
        \lim_{i \to \infty} \int_{\mathring{\Sigma}} \eta_i L_{\Qein}^h \eta_i \dvol_h = \frac{k-2}{2} \int_{\mathring{\Sigma}} \Qein^h \dvol_h < 0 ,
    \end{equation*}
    contradicting Inequality~\eqref{eqn:capacity-subcritical}.
\end{proof}
\section{Compact minimal submanifolds from nontrivial homology}
\label{sec:gmt}

In this section we use Geometric Measure Theory, following Simon's lecture notes~\cite{Simon83}, to construct compact minimal submanifolds, possibly with singularities, on certain noncompact manifolds.
As an application, we prove Theorems~\ref{thm:obstruction-sigma2}(\ref{item:obstruction-sigma2-topology}) and~\ref{thm:fang-gursky}(\ref{item:fang-gursky-topology}).

A consequence of Almgren's regularity theorem~\cite{Almgren2003} (see also~\cites{DeLellisSpadaro2014,DeLellisSpadaro2016-1,DeLellisSparado2016-2,Federer1969}) is the fact that a nontrivial integral homology class on a compact Riemannian manifold gives rise to a compact minimal submanifold with a singular set of codimension at most two.
This remains true on certain complete noncompact manifolds $(M,g)$.

\begin{proposition}
    \label{prop:minimalrepresentatives}
    Let $(M^n,g)$ be a complete Riemannian manifold that admits a compact set $K \subset M$ and a function $f \in C^\infty(M)$ such that $M \setminus K$ has nonpositive sectional curvature, $\partial K$ is a regular level set of $f$, and $f$ is convex and bounded below by $f \vert_{\partial K}$ on $M \setminus K$.
    Then every nontrivial class in $H_k(M^{n+1},\mathbb{Z})$ is represented by a compact minimal submanifold with singular set of codimension at least two.
\end{proposition}

\begin{proof}
    Denote by $\pi_K \colon M \setminus K \to K$ the nearest point projection
    \begin{equation*}
        \pi_K(x) := \arg\min \left\{ d(x,p) \suchthat p \in K \right\}
    \end{equation*}
    onto $K$.
    Consider the restriction
    \begin{equation*}
        \exp^{\perp} \colon N^+\partial K \to M
    \end{equation*}
    of the normal exponential map to the bundle of outward-pointing normal vectors along $\partial K$.
    Our assumptions on $f$ imply that $\exp^\perp(N^+\partial K) \subseteq M \setminus K$.
    The compactness of $K$ then implies that $\exp^\perp(N^+\partial K) = M \setminus K$.
    Since $\sec^g \leq 0$, we readily deduce from Toponogov's triangle comparison theorem that $\exp^\perp$ is injective, and hence is a diffeomorphism (cf.~\cite{BishopOneill1969}*{Proposition~3.9(i)}).
    Therefore $\pi_K$ is well-defined.
    
    The assumption that $\sec^g \leq 0$ on $M \setminus K$ implies, by a result of Heintze and Karcher~\cite{HeintzeKarcher1978}*{Theorem~3.2}, that
    \begin{equation*}
        \lvert d\exp^\perp(w) \rvert \geq \lvert w \rvert
    \end{equation*}
    for all $w \in T_vN^+ \partial K$.
    It follows that if $\gamma = \exp^\perp \mathop{\circ} \xi \colon [0,1] \to M \setminus K$ is a smooth curve, then
    \begin{equation*}
        L(\gamma) = \int_0^1 \lvert \dot\gamma(t) \rvert \, dt = \int_0^1 \lvert d\exp^\perp(\dot\xi(t)) \rvert \, dt \geq \int_0^1 \lvert \pi_\ast\dot\xi(t) \rvert \, dt = L(\pi_K \circ \gamma) .
    \end{equation*}
    Therefore $\Lip\pi_K \leq 1$ (cf.\ \cite{BishopOneill1969}*{Proposition~3.9(ii)}).

    Now suppose that $\omega \in H_k(M;\mathbb{Z})$ is nontrivial.
    Define
    \begin{equation*}
        \mathcal{I}_\omega := \left\{ T \in \mathcal{Z}_k(M) \suchthat T \in \omega \right\} ,
    \end{equation*}
    where $\mathcal{Z}_k(M)$ is the space of integral currents $T$ in $M$ with $\partial T = 0$.
    Pick a sequence $(T_j)$ in $\mathcal{I}_\omega$ that minimizes the mass of $\mathcal{I}_\omega$;
    i.e.
    \begin{equation*}
        \lim_{j \to \infty} \mathbf{M}(T_j) = \inf \left\{ \mathbf{M}(T) \suchthat T \in \mathcal{I}_\omega \right\}.
    \end{equation*}
    Set $T_j' := \pi_{K\#}T_j$, which has $\supp T_j' \subseteq K$ for each $j \in \mathbb{N}$.
    Since $\Lip\pi_K \leq 1$, we deduce that $(T_j')$ also minimizes the mass of $\mathcal{I}_\omega$.
    It follows from the Federer--Fleming compactness theorem~\cite{Simon83}*{Theorem~27.3} that, after passing to a subsequence if necessary, there is a $T \in \mathcal{I}_\omega$ such that $T_j' \rightharpoonup T$ and $\supp T \subseteq K$.
    In particular,
    \begin{equation*}
        \mathbf{M}(T) = \inf \left\{ \mathbf{M}(T) \suchthat T \in \mathcal{I}_\omega \right\} 
    \end{equation*}
    is a mass-minimizing current.
    Since $\omega$ is nontrivial, it holds that $T \not= 0$.
    The conclusion follows from Almgren's regularity theorem~\cite{DeLellisSpadaro2014}*{Theorem~0.1}.
\end{proof}

It is straightforward to check that conformally compact manifolds satisfy the hypotheses of Proposition~\ref{prop:minimalrepresentatives}.

\begin{lemma}
    \label{lem:cc-is-asymptotically-ch}
    Let $(M^n,g)$ be a conformally compact manifold.
    Then there is a compact convex domain $K \subset M$ and a function $f \in C^\infty(M)$ such that $M \setminus K$ has nonpositive sectional curvature, $\partial K$ is a regular level set of $f$, and $f$ is convex and bounded below by $f \vert_{\partial K}$ on $M \setminus K$.
\end{lemma}

\begin{proof}
    Let $r$ be a defining function for $(\partial_\infty M , \kc_\infty)$.
    Set $\hg := r^2g$.
    Observe that
    \begin{equation}
        \label{eqn:hessian-formula-r}
        \nabla^2r^{-1} = -r^{-2}\hnabla^2r + r^{-3}\lvert \hnabla r \rvert^2 \hg .
    \end{equation}
    Since $\lvert \hnabla r \rvert^2$ is nowhere-vanishing along $\partial_\infty M$, we can choose $c > 0$ sufficiently small such that $r^{-1}$ is convex in $\{ r < c \}$.
    It follows from Equation~\eqref{eqn:schouten-conformal-compactify} and the conformal invariance of the Weyl tensor that, by shrinking $c$ if necessary, also $\sec^g \leq 0$ on $\{ r < c \}$ (cf.\ \cite{MazzeoMelrose1987}*{Lemma~2.3}).
\end{proof}

We now use Lemma~\ref{lem:cc-is-asymptotically-ch} to prove a generalization of our topological obstructions to the existence of conformally compact Einstein manifolds with nonempty positive elliptic cones and to the existence of smooth solutions of the $\sigma_k$-Loewner--Nirenberg problem.

\begin{corollary}
    \label{cor:no-homology-in-cc}
    Let $(M^n,g)$ be a conformally compact manifold with $g \in \Gamma_k^-$.
    If the nonnegative cone $\Gamma_k^\geq$ associated to the conformal class $[g]$ is nonempty, then
    \begin{equation*}
        H_j(M ; \mathbb{Z}) = 0 \quad \text{for all} \quad j \geq n-k+1 .
    \end{equation*}
\end{corollary}

\begin{proof}
    Let $\omega \in H_j(M ; \mathbb{Z})$ be nonzero.
    Proposition~\ref{prop:minimalrepresentatives} and Lemma~\ref{lem:cc-is-asymptotically-ch} imply that there is a compact minimal submanifold $\Sigma^j \subset (M^n,g)$ with singular set of codimension at least two.
    We conclude from Proposition~\ref{prop:obstruct-via-elliptic-k-positive-singular} that $j \leq n-k$.
\end{proof}

\begin{proof}[Proof of Theorem~\ref{thm:obstruction-sigma2}(\ref{item:obstruction-sigma2-topology})]
    Apply Corollary~\ref{cor:no-homology-in-cc}.
\end{proof}

\begin{proof}[Proof of Theorem~\ref{thm:fang-gursky}(\ref{item:fang-gursky-topology})]
    Apply Corollary~\ref{cor:no-homology-in-cc}.
\end{proof}

\section{Lee eigenfunctions and the Lee k-content}
\label{sec:beta}

In this section we discuss the asymptotic behavior of Lee eigenfunctions and initiate our study of the Lee $k$-content, originally introduced by P\'erez-Ayala and Tyrrell~\cites{perezayala-tyrrell,PerezAyalaTyrrell2025} to study eigenvalue and Cheeger constant estimates on asymptotically hyperbolic submanifolds of conformally compact Einstein manifolds.

Let $(M^n,g)$ be an asymptotically hyperbolic manifold.
Lee~\cite{Lee1995}*{Proposition~4.1} showed that for each defining function $r$ for $\partial_\infty M$ there is a unique positive solution $u \in C^\infty(M)$ of
\begin{equation*}
    \begin{cases}
        \Delta u + nu = 0 , & \text{in $M$} , \\
        u = r^{-1} + O(1) , & \text{as $r \to 0$} .
    \end{cases}
\end{equation*}
We call such a solution a \defn{Lee eigenfunction}.
Moreover, if $r_1,r_2$ are defining functions for $\partial_\infty M$ such that $r_1^2g \vert_{T\partial_\infty M} = r_2^2g \vert_{T\partial_\infty M}$, then the corresponding Lee eigenfunctions coincide.
Thus there is a one-to-one correspondence between metric representatives of the conformal infinity and Lee eigenfunctions (cf.\ \cite{perezayala-tyrrell}*{Proposition~A.1}).
Note that if $u$ is a Lee eigenfunction, then $\nabla^2u - ug$ is trace-free.

Given a Lee eigenfunction $u$ on an asymptotically hyperbolic manifold $(M^n,g)$ and a positive integer $k \leq n$, we set
\begin{equation*}
    \beta_k^M(u) := \inf_M \Tr_{(k)}\bigl( u^{-1} (\nabla^2 u - ug) \bigr) .
\end{equation*}
The \defn{Lee $k$-content} of $M$ is
\begin{equation*}
    \beta_k(M) := \sup \left\{ \beta_k^M(u) \suchthat \text{$u$ is a Lee eigenfunction} \right\} .
\end{equation*}
For example, if $(H^n,g)$ is hyperbolic space, then the Lee eigenfunctions $u = \cosh \rho$ satisfy $\nabla^2u = ug$, where $\rho$ denotes the distance to a point in $H^n$.
Remark~\ref{rk:beta-upper-bound} then yields $\beta_k(H^n) = 0$.
Observe that if $\Sigma^k \subset (M^n,g)$ is a compact submanifold, then
\begin{align*}
    \beta^\Sigma(u) & := \inf_\Sigma \tr_{j^\ast g} j^\ast \bigl( u^{-1}(\nabla^2u - ug) \bigr) = -\sup_\Sigma \bigl( u^{-1} \tr ( \nabla^2u - ug )^\perp \bigr) , \\
    \beta(\Sigma) & := \sup \left\{ \beta^\Sigma(u) \suchthat \text{$u$ is a Lee eigenfunction} \right\} ,
\end{align*}
which is the original definition of the Lee $k$-content~\cites{perezayala-tyrrell,PerezAyalaTyrrell2025}, satisfies $\beta(\Sigma) \geq \beta_k(M)$.

In Section~\ref{sec:obstruct-via-beta} we develop methods for estimating the Lee $k$-content that depend on $C^2$-estimates for Lee eigenfunctions.
To that end, we record two relevant Bochner-type formulas, the first of which is due to Lee~\cite{Lee1995}.

\begin{lemma}
    \label{lem:laplace-of-lee-eigenfunction}
    Let $u$ be a Lee eigenfunction on an asymptotically hyperbolic manifold $(M^n,g)$.
    Set
    \begin{equation*}
        E := \nabla^2u - ug .
    \end{equation*}
    If $\Ric^g \geq -(n-1)g$, then
    \begin{equation*}
        \Delta (u^2 - \lv \nabla u \rv^2) \geq 2\lv E \rv^2 
    \end{equation*}
    with equality if $\Ric =-(n-1)g$.
    If additionally $\Ric^g = -(n-1)g$, then
    \begin{equation*}
        \Delta \lv E \rv^2 = -2\lv \nabla E \rv^2 + 2n\lv E \rv^2 - 4W^{abcd}E_{ad}E_{bc} .
    \end{equation*}
\end{lemma}

\begin{proof}
    Recall that
    \begin{equation*}
        \Delta \nabla u=\nabla \Delta u- \Ric(\nabla u) .
    \end{equation*}
    The assumptions that $u$ is a Lee eigenfunction and that $\Ric \geq -(n-1)g$ yield
    \begin{align*}
        \Delta(u^2 - \lv \nabla u \rv^2) & = 2u\Delta u - 2\lv \nabla u \rv^2 + 2\lv \nabla^2u\rv^2 - 2\lp \nabla u, \Delta\nabla u \rp \\
        & = 2\lv\nabla^2u  \rv^2 - 2nu^2 + 2(n-1)\lv\nabla u \rv^2 + 2\Ric(\nabla u,\nabla u) \\
        & \geq 2\lv E \rv^2 
    \end{align*}
    with equality if $\Ric = -(n-1)g$.

    Suppose now that $\Ric = -(n-1)g$.
    We compute that
    \begin{align*}
        \Delta E_{ab} & = -\nabla^c\nabla_c\nabla_a\nabla_bu + \nabla^c\nabla_c ug_{ab} \\
        & = -\nabla^c(\nabla_a\nabla_b\nabla_cu + R_{cabd}\nabla^du) + nug_{ab} \\
        & = -\nabla_a\nabla^c\nabla_b\nabla_cu + (n-1)\nabla_a\nabla_bu - 2R_{cabd}\nabla^c\nabla^du + nug_{ab} \\
        & = (n-2)\nabla_a\nabla_bu + nug_{ab} - 2R_{cabd}\nabla^c\nabla^du \\
        & = nE_{ab} - 2W_{cabd}E^{cd} ,
    \end{align*}
    where we use the Einstein assumption to write $R_{abcd} = W_{abcd} - g_{ac}g_{bd} + g_{ad}g_{bc}$ and $\nabla^dR_{abcd}=0$.
    The conclusion follows from the general identity
    \begin{equation*}
        \Delta\lv E \rv^2 = 2\lp E, \Delta E\rp - 2\lv \nabla E \rv^2 . \qedhere
    \end{equation*}
\end{proof}

In order to exploit Lemma~\ref{lem:laplace-of-lee-eigenfunction} we need to understand the asymptotic behavior of Lee eigenfunctions.
Lee~\cite{Lee1995} computed the asymptotic behavior of their gradients on conformally compact Einstein manifolds, and Guillarmou and Qing~\cite{GuillarmouQing2010} extended this under a weaker assumption on the asymptotic expansion of $g$.
We need a closely-related result that instead focuses on the asymptotics of the Ricci curvature of $g$;
see~\cite{PerezAyalaTyrrell2025} for a discussion of the relation between these assumptions.

\begin{lemma}
    \label{lem:asymptotics}
    Let $u$ be a Lee eigenfunction on an asymptotically hyperbolic manifold $(M^n,g)$ such that $\Ric \mathop{+} (n-1)g = o(1)$.
    Set $g_\infty := u^{-2}g \vert_{T\partial_\infty M}$.
    Then
    \begin{align}
        \label{eqn:lee-estimate-first-order} u^2 - \lvert \nabla u \rvert^2 & = \frac{1}{(n-1)(n-2)} R^{g_\infty} + o(1) , \\
        \label{eqn:lee-estimate-second-order} u^{-2}\lvert \nabla^2u - ug \rvert^2 & = O(r^4) ,
    \end{align}
    near $\partial_\infty M$.
\end{lemma}

\begin{remark}
    \label{rk:beta-upper-bound}
    Equation~\eqref{eqn:lee-estimate-second-order} implies that if $(M^n,g)$ is an asymptotically hyperbolic manifold with $\Ric + (n-1)g = o(1)$, then $\beta_k(M) \leq 0$ for all positive integers $k \leq n$.
\end{remark}

\begin{proof}
    Since $u$ is a Lee eigenfunction, $r := u^{-1}$ is a defining function for $\partial_\infty M$.

    We first estimate
    \begin{equation*}
        u^2 - \lvert \nabla u \rvert^2 = r^{-2} \bigl( 1 - \lvert \hnabla r \rvert^2 \bigr) ,
    \end{equation*}
    where $\hg := r^2g$.
    The identity $\Delta r^{-1} = -nr^{-1}$ and Equation~\eqref{eqn:hessian-formula-r} imply that
    \begin{equation*}
        \hDelta r = nr^{-1}\bigl( 1 - \lvert \hnabla r \rvert^2 \bigr) .
    \end{equation*}
    The assumption $\Ric + (n-1)g = o(1)$ is equivalent to $P + \frac{1}{2}g = o(1)$, and so we deduce from Equation~\eqref{eqn:schouten-conformal-compactify} that
    \begin{equation*}
        \hP + r^{-1}\hnabla^2r + \frac{1}{2n}r^{-1}\hDelta r \, \hg = 0
    \end{equation*}
    along $\partial_\infty M$.
    This has three consequences.
    First, pulling back to $\partial_\infty M$ using Equation~\eqref{eqn:cc-second-fundamental-form} readily implies that $\partial_\infty M$ is totally geodesic with respect to $\hg$, and hence $\lvert \hnabla r \rvert^2 = 1 + O(r^2)$.
    Second, taking the trace yields
    \begin{equation*}
        \hJ = \frac{1}{2}r^{-1}\hDelta r = \frac{n}{2}r^{-2}\bigl(1 - \lvert \hnabla r \rvert^2 \bigr)
    \end{equation*}
    along $\partial_{\infty} M$, where $\hJ := \tr \hP = \frac{\hR}{2(n-1)}$.
    Therefore $\lvert \hnabla r \rvert^2 = 1 - \frac{2}{n}r^2\hJ + o(r^2)$.
    Third, contracting with $\hnabla r \otimes \hnabla r$ yields
    \begin{equation*}
        \hP(\hnabla r,\hnabla r) = -\frac{1}{2}r^{-1}\bigl\langle \hnabla r , \hnabla \lvert \hnabla r \rvert^2 \bigr\rangle - \frac{1}{2}r^{-2}\bigl( 1 - \lvert \hnabla r \rvert^2 \bigr) = \frac{1}{n}\hJ
    \end{equation*}
    along $\partial_\infty M$.
    The Gauss equation (e.g.\ \cite{CaseGrahamKuoTyrrellWaldron2023a}*{Equation~(4.9c)}) now yields
    \begin{equation*}
        \frac{n-1}{n}\hJ = \frac{1}{2(n-2)}R^{g_\infty} .
    \end{equation*}
    Equation~\eqref{eqn:lee-estimate-first-order} readily follows.

    Finally, applying the conformal transformation law~\cite{Besse}*{Theorem~1.159(d)} for the Schouten tensor to $\hg = u^{-2}g$ yields
    \begin{equation*}
        \hP - \frac{1}{n}\hJ \hg = u^{-1}\Bigl( \nabla^2u + \frac{1}{n}\Delta u \, g \Bigr) + o(1) = u^{-1}(\nabla^2u-ug)+o(1) .
    \end{equation*}
    Equation~\eqref{eqn:lee-estimate-second-order} readily follows.
\end{proof}

Combining Lemmas~\ref{lem:laplace-of-lee-eigenfunction} and~\ref{lem:asymptotics} recovers the observation of Guillarmou and Qing~\cite{GuillarmouQing2010}*{p.\ 1726} that Lee's gradient estimate~\cite{Lee1995} holds under a weakening of the conformally compact Einstein condition.

\begin{corollary}
    \label{cor:lee-gradient-estimate}
    Let $(M^n,g)$ be an asymptotically hyperbolic manifold such that $\Ric + (n-1)g \geq 0$ and $R + n(n-1) = o(r^2)$.
    If $u$ is a Lee eigenfunction such that $u^{-2}g \vert_{T\partial_\infty M}$ has nonnegative scalar curvature, then
    \begin{equation*}
        u^2 > \lvert \nabla u \rvert^2 .
    \end{equation*}
\end{corollary}

\begin{proof}
    The assumptions $\Ric + (n-1)g \geq 0$ and $R + n(n-1) = o(r^2)$ together imply that $\Ric + (n-1)g = o(1)$.
    
    Set $f := u^2 - \lvert \nabla u \rvert^2$.
    On the one hand, Lemma~\ref{lem:laplace-of-lee-eigenfunction} implies that $f$ is superharmonic.
    On the other hand, Lemma~\ref{lem:asymptotics} implies that $f \vert_{\partial_\infty M} \geq 0$.
    The Strong Maximum Principle then implies that either $u^2 > \lvert \nabla u \rvert^2$ or $u^2 = \lvert \nabla u \rvert^2$.
    Since $u$ must attain its minimum in the interior of $M$, the latter conclusion would imply that $\min u = 0$, contradicting the positivity of $u$.
    Therefore $u^2 > \lvert \nabla u \rvert^2$.
\end{proof}
\section{Obstructions via the Lee content}
\label{sec:obstruct-via-beta}

In this section we use the Lee $k$-content to derive a number of obstructions to the existence of a compact minimal submanifold in a given asymptotically hyperbolic manifold.
These results culminate in the proof of Theorem~\ref{thm:obstruction-via-l2-weyl}.

While it is difficult to compute the Lee $k$-content exactly, it is possible to estimate it in at least two cases.
First, as pointed out in Section~\ref{sec:beta}, the Lee $k$-content of hyperbolic space is zero.
Second, the Lee $k$-content of an asymptotically hyperbolic manifold that admits a $k$-dimensional compact minimal submanifold is at most $-k$.
This recovers the fact that hyperbolic space does not admit a compact minimal submanifold.
Indeed, we can estimate the Lee $k$-content in terms of $k$-dimensional submanifolds with bounded mean curvature in the viscosity sense, as discussed in Subsection~\ref{subsec:background/white}.

\begin{proposition}
    \label{prop:obstruction-via-beta-invariant}
    Let $(M^n,g)$ be an asymptotically hyperbolic manifold that admits a $(k,\lambda)$-subset;
    if $\lambda > 0$, then assume additionally that
    \begin{enumerate}
        \item $\Ric + (n-1)g \geq 0$,
        \item $R + n(n-1) = o(r^2)$, and
        \item $(\partial_\infty M , \kc_\infty)$ has nonnegative Yamabe constant.
    \end{enumerate}
    Then $\beta_k(M) \leq k\bigl( \lambda - 1 \bigr)$.
    Moreover, if $\lambda > 0$, then there does not exist a Lee eigenfunction $u$ such that $\beta_k^M(u) = k(\lambda-1)$.
\end{proposition}

\begin{proof}
    Let $\Sigma \subset M$ be a $(k,\lambda)$-subset and let $u$ be a Lee eigenfunction;
    if $\lambda > 0$, then assume additionally that $u^{-2}g \vert_{T\partial_\infty M}$ has nonnegative scalar curvature.
    Pick a point $p \in \Sigma$ that realizes the maximum of $u \vert_\Sigma$.
    Corollary~\ref{cor:lee-gradient-estimate} implies that
    \begin{equation*}
        \beta_k^M(u) \leq \Tr_{(k)} u^{-1}(\nabla^2u - ug) \bigr|_p \leq k\lambda \frac{\lvert \nabla u \rvert(p)}{u(p)} - k \leq k( \lambda - 1)
    \end{equation*}
    and, moreover, $\lambda = 0$ if equality holds.
\end{proof}

We emphasize that Proposition~\ref{prop:obstruction-via-beta-invariant} does not require the gradient estimate when $\lambda = 0$;
in particular, it applies to asymptotically hyperbolic $n$-manifolds that admit compact minimal submanifolds.

In order to use Proposition~\ref{prop:obstruction-via-beta-invariant} to obstruct the existence of compact submanifolds with small mean curvature, one must derive effective lower bounds on the Lee $k$-content.
To that end, we first deduce a lower bound from an $L^\infty$-estimate for the Hessian of a Lee eigenfunction. 

\begin{lemma}
    \label{lem:hessian-to-beta}
    Let $(M^n,g)$ be an asymptotically hyperbolic manifold.
    Let $u$ be a Lee eigenfunction and set
    \begin{equation*}
        C := \frac{k(n-k)}{n}\sup_M u^{-2}\lvert \nabla^2u - ug \rvert^2 .
    \end{equation*}
    Then $\beta_k(M) \geq -\sqrt{C}$.
\end{lemma}

\begin{proof}
    Lemma~\ref{lem:subtrace-to-norm} implies that
    \begin{equation*}
        \bigl( \Tr_{(k)} u^{-1}(\nabla^2u - ug) \bigr)^2 \leq \frac{k(n-k)}{n} u^{-2}\lv \nabla^2u - ug \rv^2 \leq C .
    \end{equation*}
    Therefore $\beta_k^M(u) \geq -\sqrt{C}$.
    The conclusion readily follows.
\end{proof}

Lemma~\ref{lem:hessian-to-beta} has two immediate corollaries.
The first is an obstruction to the existence of compact minimal submanifolds in asymptotically hyperbolic manifolds.
As discussed in Section~\ref{sec:examples}, this result is sharp.

\begin{corollary}
    \label{cor:hessian-to-beta}
    Fix positive integers $k < n$.
    Let $(M,g)$ be an asymptotically hyperbolic manifold that admits a Lee eigenfunction $u$ such that
    \begin{equation*}
        \sup_M u^{-2}\lvert \nabla^2u - ug \rvert^2 < \frac{nk}{n-k} .
    \end{equation*}
    Then $(M,g)$ does not admit a $k$-dimensional compact minimal submanifold.
\end{corollary}

\begin{proof}
    Lemma~\ref{lem:hessian-to-beta} implies that $\beta_k(M) > -k$.
    We conclude from Proposition~\ref{prop:obstruction-via-beta-invariant} that $M$ admits no $(k,0)$-subsets, and hence no $k$-dimensional compact minimal submanifolds.
\end{proof}

The second corollary of Lemma~\ref{lem:hessian-to-beta} is an obstruction to the existence of compact submanifolds with small mean curvature in asymptotically hyperbolic manifolds under a suitable assumption on the Ricci curvature.

\begin{corollary}
    \label{cor:cmc-hessian-to-beta}
    Let $(M^n,g)$ be an asymptotically hyperbolic manifold for which $\Ric \mathop{+} (n-1)g \geq 0$ and $R + n(n-1) = o(r^2)$.
    Suppose additionally that there is an integer $1 \leq k < n$ and a constant $\lambda_0 \in (0,1)$ such that $(M,g)$ admits a Lee eigenfunction $u$ for which $u^{-2}g \vert_{T\partial_\infty M}$ has nonnegative scalar curvature and
    \begin{equation}
        \label{eqn:cmc-hessian-to-beta}
        \sup_M u^{-2}\lvert \nabla^2u - ug \rvert^2 \leq  \frac{nk}{n-k}( 1 - \lambda_0 )^2.
    \end{equation}
    If $\Sigma$ is a $(k,\lambda)$-subset of $M$, then $\lambda > \lambda_0$.
\end{corollary}

\begin{proof}
    Let $\Sigma$ be a $(k,\lambda)$-subset of $M$.
    Proposition~\ref{prop:obstruction-via-beta-invariant} and Lemma~\ref{lem:hessian-to-beta} yield
    \begin{equation*}
        k(\lambda_0 - 1) \leq \beta_k^M(u) < k(\lambda - 1) . \qedhere
    \end{equation*}
\end{proof}

We now turn to the proof of Theorem~\ref{thm:obstruction-via-l2-weyl}.
The basic strategy is to show that any Lee eigenfunction associated to a metric of nonnegative scalar curvature satisfies the $L^\infty$-estimate~\eqref{eqn:cmc-hessian-to-beta}.
A Bochner-type argument implies this estimate under an explicit bound on the $L^\infty$-norm
\begin{equation*}
    \lV W \rV_\infty := \sup_M W_{abcd}W^{abcd} 
\end{equation*}
of the Weyl tensor.

\begin{proposition}
    \label{prop:weyl-estimate-to-beta-function}
    Let $(M^n,g)$ be a conformally compact Einstein manifold with conformal infinity of nonnegative Yamabe type.
    Pick $\lambda_0 \in [0,1)$ and suppose that
    \begin{equation*}
        \frac{n}{2-2\lambda_0+\lambda_0^2} < k < n
    \end{equation*}
    is an integer such that
    \begin{equation*}
        \lV W \rV_\infty <\frac{n\bigl( (2-2\lambda_0+\lambda_0^2)k-n \bigr)}{2(n-k)} .
    \end{equation*}
    If $\Sigma$ is a $(k,\lambda)$-subset of $M$, then $\lambda > \lambda_0$.
\end{proposition}

\begin{proof}
    Let $\Sigma$ be a $(k,\lambda)$-subset of $M$.
    Pick a Lee eigenfunction $u$ for $(M,g)$ that is associated to a representative of the conformal infinity with nonnegative scalar curvature.
    Pick $b \in \bR$ such that
    \begin{equation*}
        n+2\lV W \rV_\infty < b < \frac{nk}{n-k}(1-\lambda_0)^2 . 
    \end{equation*}
    Set
    \begin{equation*}
        F_b := b(u^2 - \lv\nabla u\rv^2) - \lv E \rv^2,
    \end{equation*}
    where $E:=\nabla^2 u-ug$.
    On the one hand, Lemma~\ref{lem:laplace-of-lee-eigenfunction} and our choice of $b$ imply that
    \begin{equation*}
        \Delta F_b = 2\lv\nabla E\rv^2 + 2(b-n)\lv E \rv^2 + 4W^{abcd}E_{ad}E_{bc} \geq 0 .
    \end{equation*}
    On the other hand, Lemma~\ref{lem:asymptotics} implies that $F_b \vert_{\partial_\infty M} \geq 0$.
    The Maximum Principle then yields $F_b \geq 0$ in $M$.
    Combining this with Corollary~\ref{cor:lee-gradient-estimate} yields
    \begin{equation*}
        \sup_M u^{-2} \bigl\vert \nabla^2u - ug \bigr\vert^2 \leq b\sup_M u^{-2}\bigl( u^2 - \lvert \nabla u \rvert^2 \bigr) \leq b .
    \end{equation*}
    We conclude from Corollary~\ref{cor:cmc-hessian-to-beta} that $\lambda > \lambda_0$.
\end{proof}

One unsatisfactory aspect of Proposition~\ref{prop:weyl-estimate-to-beta-function} is that the assumption on the Weyl tensor is not conformally invariant.
This issue is remedied using a result of Chang, Yang, and Zhang~\cite{ChangYangZhang2025}, generalizing Theorem~\ref{thm:obstruction-via-l2-weyl}.

\begin{theorem}
    \label{thm:cmc-obstruction-via-l2-weyl}
    Let $n \geq 3$ be an integer.
    Given $\lambda_0 \in [0,1)$ and
    \begin{equation*}
        \frac{1}{2-2\lambda_0+\lambda_0^2} < \kappa < 1 ,
    \end{equation*}
    there is a constant $\varepsilon > 0$ such that if  $(M^n,g)$ is a conformally compact Einstein manifold for which $Y(\partial_\infty M,\kc_\infty) \geq 0$ and
    \begin{equation}
        \label{eqn:cmc-l2-weyl-assumption}
        \int_M \lv W \rv_{g}^{n/2} \dvol_{g} \leq \varepsilon Y(\partial_\infty M,\kc_\infty)^{(n-1)/2} ,
    \end{equation}
    then any $(k,\lambda_0)$-subset of $M$ has $k < n\kappa$.
\end{theorem}

\begin{proof}
    A result of Chang, Yang, and Zhang~\cite{ChangYangZhang2025}*{Proposition~4.6} implies that, when $n \geq 4$, there is an $\varepsilon = \varepsilon(n,\kappa)$ such that if $(M^n,g)$ is a conformally compact Einstein manifold with conformal infinity of positive Yamabe type such that Inequality~\eqref{eqn:cmc-l2-weyl-assumption} holds, then
    \begin{equation}
        \label{eqn:weyl-pointwise-estimate}
        \lV W \rV_\infty < \frac{n\bigl((2-2\lambda_0+\lambda_0^2)\kappa-1\bigr)}{2(1-\kappa)} .
    \end{equation}
    Since $W=0$ if $n=3,$ and since Inequality~\eqref{eqn:cmc-l2-weyl-assumption} trivially implies that $W=0$ when $Y(\partial_\infty M,\kc_\infty)=0$, this conclusion is also true if $n\ge 3$ and $Y(\partial_{\infty} M,\kc_{\infty})\ge 0$.

    Let $\Sigma$ be a $(k,\lambda_0)$-subset of a conformally compact Einstein manifold $(M^n,g)$ with conformal infinity of nonnegative Yamabe type such that Inequality~\eqref{eqn:cmc-l2-weyl-assumption} holds.
    Suppose to the contrary that $k \geq n\kappa$.
    Inequality~\eqref{eqn:weyl-pointwise-estimate} implies that
    \begin{equation*}
        \lV W \rV_\infty < \frac{n\bigl((2-2\lambda_0+\lambda_0^2)\kappa-1\bigr)}{2(1-\kappa)} \leq \frac{n\bigl((2-2\lambda_0+\lambda_0^2)k-n\bigr)}{2(n-k)} ,
    \end{equation*}
    contradicting Proposition~\ref{prop:weyl-estimate-to-beta-function}.
\end{proof}

\begin{proof}[Proof of Theorem~\ref{thm:obstruction-via-l2-weyl}]
    Apply Theorem~\ref{thm:cmc-obstruction-via-l2-weyl} with $\lambda_0 = 0$.
\end{proof}

We conclude by proving our topological obstruction to the existence of conformally compact Einstein $n$-manifolds with Weyl tensor of small $L^{n/2}$-norm.

\begin{proof}[Proof of Corollary~\ref{cor:topological-obstruction-via-l2-weyl}]
    Suppose first that $n = 3$.
    Then $(M^3,g) = (H^3/\Gamma , g_{\mathrm{hyp}})$ for some discrete, torsion-free, convex cocompact subgroup $\Gamma \subset \Iso(H^3)$ of the isometry group of hyperbolic $3$-space.
    After passing to the orientation double cover if necessary, we may assume that the conformal infinity is either a two-sphere or a two-torus.
    Thus $\Gamma$ is trivial or $\Gamma = \lp \gamma \rp$ is generated by a loxodromic element of $\Iso(H^3)$~\cite{Kapovich2009}*{Theorem~4.108 and p.~74}, respectively.
    In particular, the convex core of $M$ is a point or a closed geodesic, respectively.
    Since the equidistant hypersurfaces of the convex core are strictly convex~\cite{CanaryEpsteinMarden2006}*{Lemma~II.1.4.7}, we deduce from the Maximum Principle that compact minimal submanifolds are contained in the convex core, and hence have dimension at most $1$.

    Suppose now that $n \geq 4$.
    Pick $\kappa \in (1/2 , k/n)$ and let $\varepsilon = \varepsilon(n,\kappa)$ be as in Theorem~\ref{thm:obstruction-via-l2-weyl}.
    Suppose to the contrary that there is an integer $j \geq k$ such that $H_j(M;\bZ) \not= 0$.
    Proposition~\ref{prop:minimalrepresentatives} and Lemma~\ref{lem:cc-is-asymptotically-ch} imply that there is a compact minimal submanifold $\Sigma^j \subset M$ with singular set of codimension at least two.
    Then $\Sigma$ is a $(j,0)$-subset of $M$~\cite{White2016}*{Corollary~2.8}, contradicting Theorem~\ref{thm:cmc-obstruction-via-l2-weyl}.
\end{proof}

\section{Sharpness of results}
\label{sec:examples}

In this section we discuss the sharpness of our main results, including Lemma~\ref{lem:hessian-to-beta}, via a detailed analysis of certain conformally compact hyperbolic manifolds.

Given $\ell \in \bN$, we denote by $d\theta_\ell^2$ the standard metric on the unit $\ell$-sphere.
We regard $\bR^{\ell+1} = [0,\infty)_r \times S^\ell / \sim$, with $\sim$ denoting the identification of $\{ 0 \} \times S^{\ell}$ with a point.
The hyperbolic metric on $\bR^{\ell+1}$ is
\begin{equation*}
    dr^2 + \sinh^2r \, d\theta_\ell^2 .
\end{equation*}
Our examples are higher-dimensional Fuchsian manifolds that arise from a standard warped product construction (cf.\ \cites{Besse,GoverLeitner2009}).

\begin{lemma}
    \label{lem:example}
    Let $(\Sigma^k,d\psi^2)$ be a compact hyperbolic manifold, with the convention that $(\Sigma^1,d\psi^2)$ is a unit circle.
    Let $n \geq \min \{ 3, k+1 \}$ be an integer.
    Consider
    \begin{equation}
        \label{eqn:hyperbolic-example}
        (M^n,g) := \bigl( \bR^{n-k} \times \Sigma^k , dr^2 + \sinh^2r \, d\theta_{n-1-k}^2 + \cosh^2r \, d\psi^2 \bigr) .
    \end{equation}
    Then
    \begin{enumerate}
        \item $(M^n,g)$ is a conformally compact hyperbolic manifold,
        \item the Riemannian metric
        \begin{equation}
            \label{eqn:hyperbolic-compactification}
            \hg := d\theta_{n-k}^2 + d\psi^2
        \end{equation}
        on $S_+^{n-k} \times \Sigma^k$ is a compactification of $(M^n,g)$,
        \item $\{ r = 0 \} \cong \Sigma^k$ is a compact minimal submanifold of $(M^n,g)$,
        \item for each $r_0 > 0$ and $\theta_0 \in S^{n-1-k}$, the submanifold $\{ r=r_0 , \theta=\theta_0 \} \cong \Sigma^k$ has $|H| = \tanh r_0$.
    \end{enumerate}
\end{lemma}

\begin{proof}
    Direct computation (cf.\ \cite{Besse}*{Section~9.J}) yields $\Ric^{g} = -(n-1)g$.
    
    The change of variables $\tanh r = \sin \rho$, $\rho \in [0,\pi/2)$, yields
    \begin{equation*}
        (\cosh r)^{-2}g = d\rho^2 + \sin^2\rho \, d\theta_{n-1-k}^2 + d\psi^2 .
    \end{equation*}
    Equation~\eqref{eqn:hyperbolic-compactification} follows from the fact that $d\theta_{n-k}^2 = d\rho^2 + \sin^2\rho \, d\theta_{n-1-k}^2$ on the hemisphere $S_+^{n-k}$.

    Direct computation (see~\cite{Besse}*{Proposition~9.104}) yields
    \begin{equation*}
        ( \nabla_UV )^\perp = -\sinh r_0 \cosh r_0 \, \partial_r
    \end{equation*}
    whenever $U,V$ are tangent to $\{ r=r_0 , \theta=\theta_0 \}$.
    The mean curvatures for these surfaces readily follow.
\end{proof}

The explicit compactification~\eqref{eqn:hyperbolic-compactification} enables us to compute a few conformal invariants of the conformally compact hyperbolic manifold $(M^n,g)$.

\begin{corollary}
    \label{cor:k-positive-is-sharp}
    Let $(M^n,g)$ be as in Lemma~\ref{lem:example}.
    Then $(\partial_\infty M,\kc_\infty)$ has nonnegative (resp.\ positive) Yamabe type if and only if $2k \leq n-1$ (resp.\ $2k<n-1$).
    Moreover, if $2k < n$, then the Schouten tensor of the compactification~\eqref{eqn:hyperbolic-compactification} is $(2k+1)$-positive, $(2k)$-nonnegative, but not $(2k-1)$-nonnegative.
\end{corollary}

\begin{proof}
    Let $\hg$ be the compactification~\eqref{eqn:hyperbolic-compactification} of $g$.
    It follows that the conformal infinity of $(M,g)$ is
    \begin{equation*}
        \bigl( S^{n-1-k} \times \Sigma^k , [ d\theta_{n-1-k}^2 + d\psi^2 ] \bigr) .
    \end{equation*}
    Since $d\theta_{n-1-k}^2+d\psi^2$ has scalar curvature $(n-2)(n-1-2k),$ the conformal infinity has nonnegative (resp.\ positive) Yamabe type if and only if $2k \leq n-1$ (resp. $2k < n-1$).
    
    Direct computation shows that
    \begin{equation*}
        P^{\hg} = -\frac{1}{2}d\psi^2 \oplus \frac{1}{2}d\theta_{n-k}^2 .
    \end{equation*}
    Suppose that $2k < n$.
    It is apparent that $P^g$ is $(2k+1)$-positive, $(2k)$-nonnegative, but not $(2k-1)$-nonnegative.
\end{proof}

The first consequence of Lemma~\ref{lem:example} is the sharpness of the submanifold dimension bounds in Corollary~\ref{cor:obstruct-via-schouten-k-positive}.
We establish this using the quotient $H^n / \bZ$, which is the case $k=1$ of Lemma~\ref{lem:example}.

\begin{corollary}
    \label{cor:obstruct-via-schouten-k-positive-sharp}
    Consider the conformally compact hyperbolic manifold
    \begin{equation*}
        ( M^n , g ) := \bigl( \bR^{n-1} \times S^1 , dr^2 + \sinh^2r \, d\theta_{n-2}^2 + \cosh^2r \, d\psi^2 \bigr) .
    \end{equation*}
    Then $P^g$ is $1$-negative, $(M,g)$ contains a closed geodesic, and there is a $\hg \in [g]$ for which $P^{\hg}$ is $2$-nonnegative.
\end{corollary}

\begin{proof}
    Lemma~\ref{lem:example} implies that $P^{g} = -\frac{1}{2}g$, which is clearly $1$-negative, and that $\Sigma := \{ r = 0 \}$ is a closed geodesic.
    Corollary~\ref{cor:k-positive-is-sharp} yields a $\hg \in [g]$ for which $P^{\hg}$ is $2$-nonnegative.
\end{proof}

The second consequence of Lemma~\ref{lem:example} is the asymptotic sharpness of Theorem~\ref{thm:nonpositive-curvature-obstruct} when $\lambda < 0$.
We also establish this using the quotient $H^n / \bZ$.

\begin{corollary}
    \label{cor:einstein-cmc-obstruct-sharp}
    Consider the conformally compact hyperbolic manifold
    \begin{equation*}
        ( M^n , g ) := \bigl( \bR^{n-1} \times S^1 , dr^2 + \sinh^2r \, d\theta_{n-2}^2 + \cosh^2r \, d\psi^2 \bigr) .
    \end{equation*}
    Let $\gamma \colon S^1 \to (S^{n-2} , d\theta^2)$ be a closed geodesic, fix $r \in (0,\infty)$, and set
    \begin{equation*}
        T^2 := \left\{ \bigl( r , \gamma(s) , \psi \bigr) \in M \suchthat s , \psi \in S^1 \right\} .
    \end{equation*}
    Then $(M,g)$ has a compactification with $2$-nonnegative Schouten tensor and $T^2$ is a compact surface with $\lv H \rv_g = \coth 2r \searrow 1$ as $r \to \infty$.
\end{corollary}

\begin{proof}
    Direct computation yields
    \begin{equation*}
        \lvert H \rvert_g = \frac{1}{2}\bigl( \coth r + \tanh r \bigr) = \coth 2r .
    \end{equation*}
    Corollary~\ref{cor:k-positive-is-sharp} implies that the compactification~\eqref{eqn:hyperbolic-compactification} of $g$ has $2$-nonnegative Schouten tensor.
\end{proof}

The third consequence of Lemma~\ref{lem:example} is the asymptotic sharpness of Theorem~\ref{thm:obstruction-via-l2-weyl}.
This follows by taking the asymptotic limit $k \to \infty$ in the following example.

\begin{corollary}
    \label{cor:obstruction-via-l2-weyl-sharp}
    Let $(\Sigma^k,d\psi^2)$, $k \geq 2$, be a compact hyperbolic manifold.
    Then
    \begin{equation*}
        (M^{2k+1},g) := \bigl( \bR^{k+1} \times \Sigma^k , dr^2 + \sinh^2r \, d\theta_{k}^2 + \cosh^2r \, d\psi^2 \bigr)
    \end{equation*}
    is a conformally compact hyperbolic manifold with conformal infinity of nonnegative Yamabe type that admits a $k$-dimensional compact minimal submanifold.
\end{corollary}

\begin{proof}
    Lemma~\ref{lem:example} implies that $(M,g)$ is a conformally compact hyperbolic manifold and that $\{ r = 0 \}$ is a $k$-dimensional compact minimal submanifold.
    Corollary~\ref{cor:k-positive-is-sharp} implies that the conformal infinity of $(M,g)$ has nonnegative Yamabe type.
\end{proof}

In order to apply Lemma~\ref{lem:example} to demonstrate the sharpness of Corollary~\ref{cor:hessian-to-beta}, and hence of Proposition~\ref{prop:obstruction-via-beta-invariant}, we carefully study a Lee eigenfunction of the conformally compact hyperbolic manifold~\eqref{eqn:hyperbolic-example}.

\begin{lemma}
    \label{lem:lee-eigenfunction-hyperbolic-example}
    Let $n \geq 3$ be an integer and let $(\Sigma^k,d\psi^2)$, $k < n - 1$, be a compact hyperbolic manifold.
    Set
    \begin{equation*}
        ( M^n , g ) := \bigl( \mathbb{R}^{n-k} \times \Sigma^k , dr^2 + \sinh^2r \, d\theta_{n-k-1}^2 + \cosh^2r \, d\psi^2 \bigr) .
    \end{equation*}
    Then $\{ r = 0 \} \cong \Sigma^k \subset (M,g)$ is a compact minimal submanifold that lies in a level set of a Lee eigenfunction $u$ that satisfies
    \begin{equation*}
        \sup_M u^{-2}\lvert \nabla^2u - ug \rvert^2 = \frac{nk}{n-k} .
    \end{equation*}
\end{lemma}

\begin{proof}
    Lemma~\ref{lem:example} implies that $(M,g)$ is a conformally compact hyperbolic manifold and that $\{ r = 0 \} \cong \Sigma^k \subset (M,g)$ is a compact minimal submanifold.
    Moreover, the reciprocal of $x := \cosh r$ is a defining function for $\partial_\infty M$.

    Let $f \colon \bR \to \bR$ and set $u := f \circ x$.
    Direct computation implies that
    \begin{equation}
        \label{eqn:samuel-hessian}
        \nabla^2u = \bigl( (x^2-1)f'' + xf' \bigr) \, dr^2 + x(x^2-1)f'\,d\theta_{n-1-k}^2 + x(x^2-1)f' \, d\psi^2 .
    \end{equation}
    In particular, $u$ is a Lee eigenfunction if and only if
    \begin{equation}
        \label{eqn:samuel-ode}
        (x^2-1)f'' + (nx - kx^{-1})f' - nf = 0
    \end{equation}
    and $f$ is smooth on $[1,\infty)$.
    
    Equation~\eqref{eqn:samuel-ode} is the Heun equation~\cite{NIST:DLMF}*{Section~31.2} with regular singularities at $\{ -1,0,1,\infty \}$.
    Direct computation~\cite{NIST:DLMF}*{Section~31.3(ii)} implies that the indicial roots at $x=1$ are $0$ and $(2-n+k)/2$.
    In particular,
    \begin{equation*}
        f = H\ell\bigl( 2 , -n ; n , -1 , \frac{n-k}{2} , k ; 1-x \bigr)
    \end{equation*}
    determines a Lee eigenfunction with $u\vert_{\{r=0\}} = 1$.
    We only require the facts
    \begin{equation}
        \label{eqn:initial-conditions}
        f(1) = 1 , \quad f'(1) = \frac{n}{n-k}, \quad f''(1) = -\frac{nk}{(n-k)(n+2-k)} ,
    \end{equation}
    which are a normalization, a direct consequence of Equation~\eqref{eqn:samuel-ode}, and a consequence of differentiating Equation~\eqref{eqn:samuel-ode} once, respectively.

    We first show that $\varphi := x\frac{f'}{f}-1$ takes values in $\bigl( 0 , \frac{k}{n-k} \bigr]$.
    Equation~\eqref{eqn:initial-conditions} implies that $\varphi(1) = \frac{k}{n-k}$ and $\varphi'(1) < 0$, while the asymptotic behavior of $f$ implies that $\varphi(x) \to 0$ as $x \to \infty$.
    Direct computation yields
    \begin{equation}
        \label{eqn:varphi-prime}
        x(x^2-1)\varphi' = -(x^2-1)\varphi^2 - \bigl( (n+1)x^2 - (k+1) \bigr)\varphi + k .
    \end{equation}
    Observe that if $\varphi(x)=0$, then $\varphi'(x) > 0$;
    and if $\varphi(x) = \frac{k}{n-k}$, then $\varphi'(x) < 0$.
    The claim readily follows.

    We next show that $\psi := \bigl( (n-1)x - kx^{-1} \bigr)\frac{f'}{f} - (n-1)$ takes values in $\bigl[ -\frac{k}{n-k} , 0 \bigr)$.
    Observe that
    \begin{equation*}
        \psi = \bigl( n-1 - kx^{-2} \bigr)\varphi - kx^{-2} .
    \end{equation*}
    Equation~\eqref{eqn:initial-conditions} implies that $\psi(1) = -\frac{k}{n-k}$ and $\psi'(1) > 0$.
    Direct computation using Equation~\eqref{eqn:varphi-prime} yields
    \begin{multline}
        \label{eqn:ai-first-round-computation}
        x(x^2-1)\bigl( (n-1)x^2 - k \bigr)\psi' = -x^2(x^2-1)\psi^2 \\
            - \bigl( (n-1)x^2 - k \bigr) \bigl( (n+1)x^2 - (k+1) \bigr)\psi^2 - k(n-k-1) .
    \end{multline}
    Observe that if $\psi(x)=0$, then $\psi'(x) < 0$;
    and if $\psi(x) = -\frac{k}{n-k}$, then $\psi'(x) > 0$.
    The claim readily follows.
    
    Finally, Equation~\eqref{eqn:samuel-hessian} implies that
    \begin{equation*}
        u^{-2} \lvert \nabla^2u - ug \rvert^2 = \psi^2 + (n-1-k)\varphi^2 + \frac{1}{k}\bigl( \psi - (n-1-k)\varphi \bigr)^2 .
    \end{equation*}
    We conclude from the previous two paragraphs that
    \begin{equation*}
        \sup_M u^{-2}\lvert \nabla^2u - ug \rvert^2 = \frac{nk}{n-k} . \qedhere
    \end{equation*}
\end{proof}

\bibliography{bib}
\end{document}